\documentclass[a4paper,12pt,final]{article}
\usepackage{enotez}

\usepackage{tikz}
\usepackage{xcolor}
\usepackage[utf8x]{inputenc}
\usepackage[T1]{fontenc}
\usepackage[numbers,sort]{natbib} 
\usepackage[scr=boondoxo,scrscaled=1.05]{mathalfa}
\usepackage{lmodern}
\usepackage{textcomp}
\usepackage[inkscapearea=page]{svg}
\usepackage{adjustbox}
\usepackage[a4paper,pdftex,dvips,left=2.2cm, right=2.2cm, top=2.7cm, bottom=2.7cm]{geometry}
\usepackage{amsmath,amsthm,amsfonts,amssymb,amscd,url,mathtools}
\numberwithin{equation}{section}
\usepackage[backref=page,colorlinks=false]{hyperref}
\usepackage{epsfig} 
\usepackage{faktor}
\usepackage{xfrac}
\usepackage{float}
\usepackage[english,french]{babel}
\usepackage{graphics}	
\input{xy} \xyoption{all}

\usepackage{enumerate,xcolor}
\usepackage{mathrsfs}
\usepackage{epsfig}
\usepackage[normalem]{ulem}
\usepackage[toc,page]{appendix}
\usepackage{pgfplots}
\usepackage[scr=boondoxo,scrscaled=1.05]{mathalfa}
\usepackage{comment}
\usepackage{endnotes}
\usepackage{cancel}

\makeindex

\def\exp{\mathrm{exp}}

\def\loc{\mathrm{loc}}

\def\R{\mathbb R}
\def\N{\mathbb N}

\def\vol{\operatorname{vol}}

\def\supp{\mathrm{supp}\:}

\definecolor{blue}{rgb}{0,0,225}

\def \exp{\mathrm{exp}}

\def \Id{\mathrm{id}}

\def\qand{\quad \text{and}\quad}

\def\R{\mathbb R}
\def\N{\mathbb N}

\def\d{\, \mathrm{d}}

\def\supp{\mathrm{supp}\:}

\def\Ker{\operatorname{Ker}}
\def\qand{\quad \text{and} \quad}

\def\1{{1\!\! 1}}
\theoremstyle{plain}

\usepackage{array, babel, booktabs, float, footmisc, kvoptions,multicol, nag, newtxmath, newtxtext, pdf14, pdftexcmds, ragged2e, upref, url, xcolor, xpatch, zref-base}
\usepackage[capitalize]{cleveref}

\theoremstyle{plain}
\newtheorem{thm}{Theorem}[section]
\newtheorem{theorem}[thm]{Theorem}

\newtheorem{proposition}[thm]{Proposition}

\newtheorem{corollary}[thm]{Corollary}
\newtheorem{lemma}[thm]{Lemma}
\newtheorem{remark}[thm]{Remark}
\newtheorem{fact}[thm]{Fact}

\newtheorem{theo}{Theorem}

\crefname{theo}{Theorem}{Theorems}
\crefname{lemma}{Lemma}{Lemmas}
\crefname{prop}{Proposition}{Propositions}
\crefname{corollary}{Corollary}{Corollaries}
\crefname{theorem}{Theorem}{Theorems}
\crefname{definition}{Definition}{Definitions}
\crefname{remark}{Remark}{Remarks}
\crefname{example}{Example}{Examples}
\crefname{conjecture}{Conjecture}{Conjectures}
\crefname{claim}{Claim}{Claims}
\crefname{problem}{Problem}{Problems}
\crefname{fact}{Fact}{Facts} 
\crefname{quest}{Question}{Questions}
\crefname{conj}{Conjecture}{Conjectures}

\renewcommand*{\backref}[1]{}
\renewcommand*{\backrefalt}[4]{\quad \tiny 
	\ifcase #1 (\textbf{NOT CITED.})%
	\or    (Cited on page~#2.)%
	\else   (Cited on pages~#2.)%
	\fi}
\usepackage{libertine}

\def \Scl{\mathsf{scl}}
\def \scl{\mathit{scl}}

\def \dim{\mathsf{dim}}
\def \ord{\mathsf{ord}}

\def \R{\mathbb{R}}
\def \N{\mathbb{N}}

\begin{document}
	\selectlanguage{english}
	\title{Multifractal analysis of Gaussian measures\\  on Hilbert spaces}
	\author{  Aihua Fan,
		\endnote{
			Aihua Fan: LAMFA, UMR 7352, University of Picardie, 33 Rue Saint Leu, 80039, Amiens, France and Institute for Math $\&$ AI, Wuhan University, Wuhan, Hubei 430072, China. \ {\em Email address}: ai-hua.fan@u-picardie.fr} 
		Mathieu Helfter, \endnote{Mathieu Helfter: 
			Institute of Science and Technology Austria (ISTA), Klosterneuburg, Lower Austria. \ {\em Email address}: mathieu.helfter@ist.ac.at}
		Lingmin Liao, \endnote{Lingmin Liao: 
			School of Mathematics and Statistics, Wuhan University, Wuhan, Hubei 430072, China. \ {\em Email address}: lmliao@whu.edu.cn}
		Dingkang Ren \endnote{Dingkang Ren: 
			School of Mathematics and Statistics, Wuhan University, Wuhan, Hubei 430072, China. \ {\em Email address}: dkren.math@whu.edu.cn}
		\& Xin Zhang \endnote{Xin Zhang: 
			School of Mathematics and Statistics, Wuhan University, Wuhan, Hubei 430072, China. \ {\em Email address}: xinzhang2022@whu.edu.cn} }

	%\date{\today}
	\date{}

	\maketitle
	\begingroup
	
	\renewcommand{\thefootnote}{}
	
	\footnotetext[1]{%
		}

	\renewcommand{\thefootnote}{}
	\footnotetext[2]{% \
		}

	\endgroup
	
	\maketitle
	\selectlanguage{english}
	\begin{abstract} 
		We study how small ball probabilities depend on the centre for a   non-degenerate Gaussian measure $\mu$ on an infinite dimensional Hilbert space $\mathcal H$. These probabilities decay faster than any power of the radius, so we describe their behaviour using the stretched-exponential scalings \( \ord_h(r):=\exp(-r^{-h})  \), indexed by $h>0$ and defined for \(r>0\). This family defines local orders, which describe the decay of \(\mu(B(x,r))\) as \(r\downarrow0\) for $x\in \mathcal H$.  These scalings define Hausdorff and packing orders, which measure the size of sets by replacing the usual power-law decay with this stretched-exponential family.
		We determine the complete multifractal spectrum of every such measure \(\mu\) whose covariance eigenvalues satisfy \( \lambda_n=n^{-d +o(1)} \) as \(n \to \infty \), for some \(d >1 \). Precisely, let \( E_\mu(h) \) be the set of points at which the local order of \( \mu \) equals \(h\). We prove that \( E_\mu(h)=\emptyset \) for \(0<h<\frac{2}{d-1}\), whereas, for every \(h\ge \frac{2}{d-1}\), the Hausdorff and packing orders of $E_\mu(h)$ are \( \ord_H E_\mu(h) = \ord_P E_\mu(h) = \frac{h+2}{d}\).

	\end{abstract}

	\tableofcontents
	
	\section{Introduction}
	Multifractal analysis is a fruitful tool for studying the local behaviour of a measure, thereby providing a more detailed description of
	its geometric structure. In the classical setting, for a Borel probability measure $\mu$ on a finite dimensional metric space, say on the Euclidean space $\mathbb{R}^n$, 
	its local dimension is defined by
	\[
	\dim_{\loc} \,\mu(x):=\lim_{r\downarrow0}
	\frac{\log\mu(B(x,r))}{\log r}
	\]
	whenever the limit exists, where $B(x,r)$ denotes the closed Euclidean ball centred at $x$ with radius $r$. The points sharing the same local dimension are
	grouped into the level sets
	\[
	E_\mu(h)
	:=
	\left\{x\in\mathbb R^n:
	\dim_{\mathrm{loc}}\,\mu(x)=h\right\},
	\qquad \text{for } h\geq0.
	\] 
	Classical multifractal analysis focuses on the study of  Hausdorff and packing (or Tricot) dimensions of these level sets,
	which together describe the multifractal spectra of the measure.  In finite dimensional settings, this point of view has been developed extensively for self-similar measures,
	Gibbs measures, Birkhoff averages, random cascades,  H\"older exponents, and related objects; see, for instance,
	\cite{fan1994dimensions,Fan2021,pesin1997,pesin2001multifractal,olsen1995,olsen2003multifractal,Jaffard96,Jaffard99}.

	\iffalse
	This point of view has been developed extensively for self-similar measures, Gibbs measures, Birkhoff averages, random cascades, and related objects; see,
	for instance,
	\cite{fan1994dimensions,Fan2021,pesin1997,pesin2001multifractal,olsen1995,olsen2003multifractal}.
	\fi
	
	The purpose of the present paper is to study the multifractal formalism in infinite dimensional spaces. Such a  formalism was first developed in \cite{fanhelfter2026}
	and applied to  the Wiener measure, the probability law of standard Brownian motion. In the present paper, we  consider %more general
	Gaussian  measures on infinite dimensional Hilbert spaces.  It is worth noting that classical dimensions are often too coarse to distinguish between sets of zero measure in infinite dimensional spaces.
	Indeed, natural Gaussian measures on Hilbert or Banach spaces are supported on some sets of infinite  dimension, and the decay of small ball probabilities is no longer polynomial in the radius. Instead, small ball probabilities typically have stretched-exponential asymptotics of the form
	\[
	-\log\mu(B(x,r))\asymp r^{-h(x)}
	\qquad \text{as } r\downarrow0,
	\]
	where $B(x,r)$ denotes the  closed ball centred at $x$ with radius $r$ in the corresponding spaces, and $a \asymp b$ means that $cb\leq a \leq Cb$ for some constants $0<c\leq C$.
	Thus the correct object of study is no longer the local dimension, but the exponent \(h(x)\), which governs  this exponential scale.

	We adopt the framework of scales introduced in \cite{kloeckner12} and further independently developed under stronger separation
	conditions in \cite{helfter2025scales}.
	The family of power gauges \(r^h\)  (indexed by  \(h>0\))  is the usual dimensional scaling.  
	In this paper, we replace it with the following  \emph{order} scaling 
	\[
	\ord_h(r):=\exp(-r^{-h}),
	\qquad  \text{ for }  h>0.
	\]
	This family satisfies the separation property in \cite{kloeckner12}, as well as the stronger conditions imposed in  \cite{helfter2025scales}.
	For a Borel probability measure \(\mu\) on a metric space, the corresponding local order at \(x\) measures the asymptotic decay of \(\mu(B(x,r))\) relative
	to \(\exp(-r^{-h})\) and is defined by 
	\[
	\ord_{\loc} \mu(x):=\lim_{r\downarrow 0} \frac{\log \log \frac{1}{\mu(B(x,r))}}{-\log r}
	\]
	%\[
	%\ord_{\loc} \mu(x):=\lim_{r\downarrow 0} \frac{\log \log \frac{1}{\mu(B(x,r))}}{-\log r},
	%\]
	when the limit exists.

	Let $(X,d)$ be a  metric space, and  let $\mathcal{H}^{\varphi}$ and $\mathcal{P}^{\varphi}$ denote, respectively, the Hausdorff and packing measures on $X$ associated with a gauge function $\varphi$. For a subset $A\subset X$,  define its Hausdorff and packing orders by
	\[
	\ord_H(A)
	:=
	\sup
	\left\{
	h>0:
	\mathcal{H}^{\ord_h}(A)=+\infty
	\right\}
	=
	\inf
	\left\{
	h>0:
	\mathcal{H}^{\ord_h}(A)=0
	\right\},
	\]
	\[
	\ord_P(A)
	:=
	\sup
	\left\{
	h>0:
	\mathcal P^{\ord_h}(A)=+\infty
	\right\}
	=
	\inf
	\left\{
	h>0:
	\mathcal P^{\ord_h}(A)=0
	\right\}.
	\]
	The Hausdorff and packing orders provide
	natural substitutes for Hausdorff and packing dimensions in infinite dimensions. For more details, see Section \ref{sec:scaling-scale}  or  \cite{helfter2025scales}.

	In this paper, we consider  non-degenerate Gaussian measures $\mu$ on an infinite dimensional real separable Hilbert space $\mathcal{H}$. Non-degenerate here means that the measure has full support.
	Let $(\lambda_n)_{n\geq1}$ be the eigenvalues of the covariance operator $Q_\mu$ of $\mu$, arranged in non-increasing order and counted with multiplicity, and let $(f_n)_{n\ge1}$ be a corresponding orthonormal eigenbasis of $\mathcal H$ such that
	$$
	Q_\mu f_n=\lambda_n f_n,\qquad \forall n\geq1.
	$$
	Under this basis $(f_n)_{n\ge1}$, every such Gaussian measure $\mu$ on  $\mathcal{H}$ can be  identified
	with the centred diagonal Gaussian product measure
	$$
	\bigotimes_{n\geq1} N(0,\lambda_n)
	$$
	on the Hilbert space $\ell^2(\mathbb N)$ after centring and an orthonormal change of coordinates. We shall assume  the following power decay condition
	% with well defined power decay 
	\begin{equation}\tag{C-PD} \label{assumption}
		d(\mu): = \lim_{n\to\infty}
		\frac{-\log\lambda_n}{\log n} \in \left(1, \infty \right),
	\end{equation}
	which is equivalent to 
	\begin{equation}\tag{EC-PD}\label{eq:assumption-equivalent}
		\lambda_n=n^{-d(\mu)+o(1)} \qquad \text{as }
		n\to\infty.	
	\end{equation}
	Let $m:=\int_{\mathcal H}x\,\mathrm{d}\mu(x)$  be the mean for such a Gaussian measure $\mu$. 
	By Sytaja's formula (see Theorem~\ref{thm:almost-sure-local-order}),   the small ball probability of $\mu$ centred
	at $m$ behaves as follows
	\[
	-\log\mu(B(m,r))
	=
	r^{-\frac{2}{d(\mu)-1}+o(1)} 
	\qquad \text{as } r\downarrow0.
	\]
	This  indicates that the order scaling is an appropriate scaling for studying the local behaviour of the measure $\mu$.
	
	The main result of the paper is the obtention of a complete  multifractal formalism in terms of orders  for the Gaussian measures
	\(\mu\) satisfying the condition \eqref{assumption}.  For \(h>0\), let
	\[
	E_{\mu}(h)
	:=
	\{x\in \mathcal{H}:\ord_{\loc} \mu(x)=h\}
	\]
	be the level set of points at which the local order of \(\mu\) is equal to \(h\).

	\begin{theo}
		\label{thm:main-polynomial-gen}
		Let $\mathcal{H}$ be an infinite dimensional real separable Hilbert space. Let $ \mu$ be a non-degenerate  Gaussian measure on $\mathcal{H}$ satisfying the power decay condition \eqref{assumption}.
		%	\begin{equation*} %\label{cond:dmu}
			%		1/2 < d(\mu) < \infty . 
			%	\end{equation*}
		Then $ E_\mu(h) = \emptyset$ for every $ 0 < h < \frac{2}{ d(\mu) -1}$, while for every $ h \ge \frac{2}{ d(\mu) -1}$, one has 
		\[  \ord_H E_\mu(h) = \ord_P E_\mu (h) = \frac{h+2}{ d(\mu)} .\]
	\end{theo}
	
	%Understanding the asymptotic behaviour of small ball probabilities is essential for determining the multifractal spectrum. 
	Li and Linde~\cite{LiLinde93} gave an
	asymptotic formula for the small ball probability at
	each fixed centre, generalizing Sytaja’s formula.  This generalized formula involves
	nontrivial implicit functions. It is not evident how one can use it to 
	reveal the geometric properties of the measure that we investigate. We 
	adopt an approach based on the shifted
	small ball inequalities of Kuelbs, Li and Linde~\cite{KLL1994} to study the asymptotic behaviour of small ball probabilities for random centres.
	
	The proof strategy for Theorem~\ref{thm:main-polynomial-gen} is  sketched, up to some technical details, as follows.
	Without loss of  generality, we may assume that $\mu$ is centred  since translation does not change its power decay or the orders of its level sets.  For $ 0 < h < \frac{2}{d(\mu) -1}$, the emptiness of these level sets $E_\mu(h)$ follows from
	Anderson's inequality \cite[Theorem 1]{Anderson1955}, which states that the
	local order of $\mu$ at an arbitrary point  cannot be smaller than that at the origin. 
	%Theorem~\ref{thm:almost-sure-local-order} shows the latter equals $\frac{2}{2d(\mu)-1}$.

	For $ h \ge \frac{2}{d(\mu) -1}$, the lower bound in Theorem~\ref{thm:main-polynomial-gen} 
	is obtained by testing the level set $E_\mu(h)$ against an auxiliary centred Gaussian measure $\nu$ on $\mathcal H$. Recall that $(\lambda_n)_{n\geq1}$ and		
	$(f_n)_{n\geq1}$ denote the eigenvalues and the corresponding orthonormal eigenbasis of the covariance operator of $\mu$. For some $\beta>1/2 $ chosen below,  the covariance
	operator $Q_\nu$ of  $\nu$ is given by
	\[
	Q_\nu f_n
	=
	\lambda_n n^{d(\mu)-2\beta} f_n,
	\qquad \forall n\geq1  .
	\]
	%Observe that 
	This auxiliary  measure $\nu$ is also a non-degenerate Gaussian
	measure with well defined power decay $d(\nu)=2\beta$. %, which satisfies the conditions in Theorem \ref{thm:main-polynomial-gen}.  
	More precisely,  the parameter \(\beta= \frac{d(\mu)}{h+2} + \frac12\) is chosen  so that $ \nu\left( E_\mu(h) \right) =1$.  The mass distribution principle \cite[Corollary 1.2]{fanhelfter2026} then yields the lower bound
	\[
	\ord_H E_{\mu}(h)
	\ge \frac{2}{d(\nu)-1}=
	\frac{h+2}{d(\mu)}.
	\]

	The upper bound  in~\cref{thm:main-polynomial-gen}  is obtained from Cameron--Martin energy estimates
	and metric entropy bounds.  If \(x\in E_{\mu}(h)\), then the small ball probability \(\mu(B(x,r))\) cannot be too small, and therefore \(x\) must be
	within distance \(r\) from a Cameron--Martin vector whose  Cameron--Martin norm %\(H_{\mu}\)-norm 
	is at most of order \(r^{-h/2}\).  Thus \(E_{\mu}(h)\) is contained in the \(r\)-neighbourhood of a  Cameron--Martin ball of the form
	\[
	E(r):=\left\{
	y\in \mathcal H:
	\sum_{n=1}^{\infty}\frac{|\langle y, f_n \rangle_{\mathcal{H}}|^2}{\lambda_n}
	\le C r^{-h}
	\right\},
	\]
	for some suitable constant $ C>0$.
	%Let \(N(r)\) be the covering number of \(E(r)\) by balls of radius \(r\). 
	Combining the power decay condition \eqref{eq:assumption-equivalent} with the covering number estimate for $E(r)$ obtained
	from \cref{thm:ellipsoid-entropy}, we obtain
	\[
	\ord_P E_{\mu}(h)
	\le
	\frac{h+2}{d(\mu)}.
	\]

	Let $L^2([0,1])$ denote the Hilbert space of square-integrable real-valued functions on $[0,1]$. Then  the law $W^H$ of fractional Brownian motion with 
	Hurst parameter $H\in(0,1)$, viewed as a Gaussian measure on $L^2([0,1])$, satisfies the assumptions of Theorem~\ref{thm:main-polynomial-gen}.
	Indeed, the eigenvalues $(\lambda_n)_{n\geq1}$ of its covariance operator satisfy
	$
	\lambda_n\asymp n^{-(2H+1)} $; see e.g.~\cite[Theorem~1]{Bronski2003}.
	Consequently, the power decay $d(W^H)$ is well defined and satisfies 
	\[
	d(W^H)=2H+1 \in\left(1,3\right).
	\]
	We thus obtain the following corollary.

	\begin{corollary}\label{coro:wiener-measures}
		Let $W^H$ be the probability law on $ L^2 ([0,1])$ of  a fractional Brownian motion with Hurst parameter $ H \in (0,1)$. %Its multifractal spectrum is given as follows.
		For $ 0 <  h < H^{-1}$, the level set $ E_{W^H} (h)$ is empty, while for every $ h \ge H^{-1}$, one has 
		\[ 
		\ord_H E_{W^H} (h) =  \ord_P E_{W^H} (h) = \frac{h+2}{2H+1}.
		\] 
	\end{corollary} 
	
	Recall that Theorem~C
	in \cite{fanhelfter2026}
	provides %the first explicit description of 
	the multifractal spectrum of the Wiener measure $W$ on $C_0([0,1])$, the space of continuous functions on $[0,1]$ vanishing at $0$, equipped with the uniform norm.  
	Remark that  the spectrum obtained in \cite{fanhelfter2026} agrees with that of $W=W^{1/2}$  in Corollary~\ref{coro:wiener-measures}.
	More precisely,
	\[
	\ord_H E_{W^{1/2}}(h)
	=
	\ord_P E_{W^{1/2}}(h)
	=
	\frac{h+2}{2},
	\qquad \text{for } h\geq 2,
	\]
	while the corresponding level sets are empty
	for $0<h<2$. This agreement answers Question~5.2 in \cite{fanhelfter2026} when the uniform norm is replaced by the $L^2$-norm, and provides partial evidence for the metric independence
	question raised in \cite[Question~5.3]{fanhelfter2026}.  It also gives a first step in answering \cite[Question~5.5]{fanhelfter2026} and suggests that the multifractal
	geometry of Wiener measure is not particularly sensitive to the choice of the underlying function space, perhaps indicating a connection between the anisotropic structure of Gaussian measures
	and topological properties of the underlying function space.  
	\medskip

	The paper is organized as follows.  In \cref{sec:scales}, we recall the  framework  of scales and formulate the corresponding multifractal formalism.
	In \cref{sec:Preliminaries-Gaussian-measures}, we recall the basic definitions of Gaussian measures on Hilbert spaces and determine the
	Hausdorff and packing orders of the Gaussian measures considered in this paper. We also introduce the Cameron--Martin space and its associated energy.
	In \cref{sec:energy-general}, we study the minimization problem for this energy and derive asymptotic estimates for the Cameron--Martin
	energy at $\mu$-nontypical points, under additional assumptions on the Gaussian measure $\mu$. In \cref{sec:local-order-polynomial}, we then
	determine the local orders of shifted small ball probabilities for Gaussian measures in the power-law regime by estimating the corresponding
	Cameron--Martin energy. 
	Finally, in \cref{sec:results},
	we combine these ingredients to prove  \cref{thm:main-polynomial-gen} and apply it to fractional Brownian measures. The appendices contain some auxiliary results and technical proofs.

	{\em Acknowledgements.}  Aihua Fan was partially supported by NSFC (No. 12231013 and No. 12571205);  Lingmin Liao was partially supported by  
	Beijing Natural Science Foundation (JQ26002).

	\section{Scales and multifractal formalism}\label{sec:scales}

	Multifractal analysis investigates the diversity of points by grouping them according to pointwise regularity and measuring
	the level sets. In this section, we recall the multifractal formalism for measures on infinite dimensional metric spaces introduced  in \cite{fanhelfter2026}. In infinite dimensional spaces, scales play the role of classical dimensions. The associated Hausdorff and packing scales further quantify the sizes of level sets.

	\subsection{Scalings and scales} \label{sec:scaling-scale}

	We first recall the framework of scales developed in
	\cite{helfter2025scales}.
	By a {\em gauge function} we mean a continuous non-decreasing function $\varphi: [0,+\infty)\to [0, +\infty)$ such that $\varphi(0)=0$ and $\varphi(r)>0,$ for $r>0$. See Rogers~\cite{rogers1998hausdorff}. 
	A family $ \Scl = ( \scl_h)_{ h > 0 } $ of gauge functions is  called a \emph{scaling} if for every $ h > s > 0 $, there exists
	\(
	\lambda_0=\lambda_0(h,s)>1
	\)
	such that, for every \(\lambda\in(1,\lambda_0)\),
	\[ \scl_{h} ( \varepsilon)  = o ( \scl_{s} ( \varepsilon^\lambda)) \qand \scl_{h	} ( \varepsilon)  = o ( \scl_{s} ( \varepsilon) ^\lambda )\qquad \text{as }  \,
	\varepsilon\downarrow0 .   \]
	Two basic examples are the dimensional scaling
	\[
	\dim
	:=
	\bigl(r\mapsto r^h\bigr)_{h>0}
	\]
	and the order scaling
	\begin{equation}\tag{ord} \label{eq:order-scaling}
		\ord
		:=
		\bigl(r\mapsto \exp(-r^{-h})\bigr)_{h>0}.
	\end{equation}
	The former is used to define the dimensional invariants, whereas the latter is used to describe natural infinite dimensional objects. This exponential decay  first appeared to describe covering numbers of some functional spaces  by Kolmogorov and Tikhomirov in~\cite{tikhomirov1993varepsilon}.  Moreover, order  has also been used to study  various other infinite dimensional settings, such as ergodic decomposition for measurable dynamical systems on smooth manifolds, see \cite{helfter2025scales,berger2026, berger2020complexities,berger2021emergence};  standard Brownian motion, see \cite{helfter2025scales,fanhelfter2026}; orbit complexity and
	entropy scales in topological dynamical systems, see \cite{xiechenzhou2026}; and    Gaussian  measures on  Hilbert spaces, see \cite{dereichproba05,DLL1998,kuelbs1993metric,KLL1994,li1999approximation}.

	Theorem \ref{thm:almost-sure-local-order} shows the following  asymptotic behaviour at the origin for the centred Gaussian measures $\mu$ considered in this paper:
	\[
	-\log\mu(B(0,r))
	= r^{-\frac{2}{d(\mu)-1}+o(1)}
	\qquad \text{as } r\downarrow0.
	\]
	Hence, we also focus on the order scaling  \eqref{eq:order-scaling} throughout this paper. For simplicity, the notions below are
	presented in this setting, although they also apply to general scalings.

	We first  present the notion of Hausdorff order, which generalizes the Hausdorff dimension. We now recall the construction of the Hausdorff outer measure associated with a gauge function; see
	\cite{rogers1998hausdorff,mattila1997measure,
		falconer1997techniques}.

	Let \((X,d)\) be a metric space, and let \(\varphi\) be a gauge function. For every subset $A\subset X$ and  \(\varepsilon>0\), define
	\[
	\mathcal{H}_{\varepsilon}^{\varphi}(A)
	:=
	\inf
	\left\{
	\sum_{j\in J}\varphi(r_j):
	J\text{ is countable}, \,
	A\subseteq\bigcup_{j\in J}B(x_j,r_j), \,
	x_j\in X,\, 0<r_j\le\varepsilon,\, \forall j\in J
	\right\},
	\]
	where \(B(x_j,r_j)\) denotes the closed ball centred at \(x_j\) with radius \(r_j\). Such a family
	\(
	\bigl(B(x_j,r_j)\bigr)_{j\in J}
	\)
	is called an \(\varepsilon\)-cover of \(A\). If \(0<\varepsilon_1<\varepsilon_2\), then
	\(
	\mathcal{H}_{\varepsilon_1}^{\varphi}(A)
	\ge
	\mathcal{H}_{\varepsilon_2}^{\varphi}(A).
	\)
	Hence \(\mathcal{H}_{\varepsilon}^{\varphi}(A)\) is non-decreasing as
	\(\varepsilon\downarrow0\), and we may define
	\[
	\mathcal{H}^{\varphi}(A)
	:=
	\lim_{\varepsilon\downarrow0}
	\mathcal{H}_{\varepsilon}^{\varphi}(A)
	=
	\sup_{\varepsilon>0}
	\mathcal{H}_{\varepsilon}^{\varphi}(A).
	\]
	Here, \(\mathcal{H}^{\varphi}\) defines a Borel regular outer measure on \(X\), which  is  called the \(\varphi\)-Hausdorff measure.
	
	We can now define the Hausdorff order associated with the order scaling $\ord=(\ord_h)_{h>0}$.
	For any subset $A$ of a metric space \( (X,d)\), its Hausdorff order is defined by
	\[
	%\Scl_H(A)
	\ord_H(A)
	:=
	\sup
	\left\{
	h>0:
	\mathcal{H}^{%\scl_h
		\ord_h}(A)=+\infty
	\right\}
	=
	\inf
	\left\{
	h>0:
	\mathcal{H}^{%\scl_h
		\ord_h}(A)=0
	\right\}.
	\]
	It was proved in   \cite{helfter2025scales}   that the supremum and  the infimum above coincide.

	We now recall Tricot's construction of the packing measure \cite{tricot1982two} and  the associated packing order.  
	
	Let $(X,d)$ be a metric space.  For every $A\subset X$ and \(\varepsilon>0\), an \(\varepsilon\)-packing of \(A\) is a countable family
	\(\bigl(B(x_i,r_i)\bigr)_{i\in I}\)
	of pairwise disjoint balls in \(X\) such that \(x_i\in A,\, 0<r_i\le\varepsilon\) for every $i\in I.$ For a gauge function \(\varphi\), define
	\[
	\mathcal P_\varepsilon^\varphi(A)
	:=
	\sup
	\left\{
	\sum_{i\in I}\varphi(r_i):
	\bigl(B(x_i,r_i)\bigr)_{i\in I}
	\text{ is an }\varepsilon\text{-packing of } A
	\right\}.
	\]
	If \(0<\varepsilon_1<\varepsilon_2\), then
	\(\mathcal P_{\varepsilon_1}^\varphi(A) \le \mathcal P_{\varepsilon_2}^\varphi(A).\)
	Hence, we can define
	\[
	\mathcal P_0^\varphi(A)
	:=
	\lim_{\varepsilon\downarrow0}
	\mathcal P_\varepsilon^\varphi(A)
	=
	\inf_{\varepsilon>0}
	\mathcal P_\varepsilon^\varphi(A).
	\]
	Following Tricot \cite{tricot1982two}, we can define the outer measure from this quantity: 
	\[
	\mathcal P^\varphi(A)
	:=
	\inf
	\left\{
	\sum_{n=1}^{\infty}\mathcal P_0^\varphi(A_n):
	A\subseteq\bigcup_{n=1}^{\infty}A_n,\quad
	A_n\subseteq X
	\right\}.
	\]
	The set function \(\mathcal P^\varphi\) is the \(\varphi\)-packing outer measure, which is also called the \(\varphi\)-packing measure.
	
	We can now  provide the definition of  the packing order associated with the order scaling $\ord=(\ord_h)_{h>0}$. %scale associated with order scaling.%a scaling \(
	%\Scl=(\scl_h)_{h>0}\). 
	The packing order of \(A\subset X\) is defined by
	\[
	%\Scl_P(A)
	\ord_P(A)
	:=
	\sup
	\left\{
	h>0:
	\mathcal P^{%\scl_h
		\ord_h}(A)=+\infty
	\right\}
	=
	\inf
	\left\{
	h>0:
	\mathcal P^{%\scl_h
		\ord_h}(A)=0
	\right\}.
	\]
	The supremum and infimum in this definition coincide; see also \cite{helfter2025scales}.

	Let $A$ be a subset of  a metric space \((X,d)\). Let $N_\varepsilon(A)$ denote the minimum number of closed balls of radius  $\varepsilon>0$  required to cover $A$. 
	For the  order scaling $\ord=(\ord_h)_{h>0}$, %a scaling \(
	%\Scl=(\scl_h)_{h>0}\),  
	the lower and upper box orders of $A\subset X$ can be defined respectively by 
	\[
	\underline{%\Scl
		\ord}_{B} A 
	=\liminf_{\varepsilon \downarrow 0} \frac{\log \log N_{\varepsilon}(A)}{-\log \varepsilon},\quad \overline{%\Scl
		\ord}_{B} A 
	= \limsup_{\varepsilon \downarrow 0} \frac{\log \log N_{\varepsilon}(A)}{-\log \varepsilon}.
	\]
	Here, we adopt the convention that both box orders are zero for the empty set and singleton sets.
	These quantities can be viewed as generalizations of the usual lower and upper box dimensions.
	
	The following  counterparts of the classical inequalities between Hausdorff, packing, lower and upper box dimensions were established in  \cite[Theorem~A]{helfter2025scales}.

	\begin{theorem}
		\label{thm:Hausdorff-packing-scales}
		Let \((X,d)\) be a metric space
		%	let
		%	\(
		%	\Scl=(\scl_h)_{h>0}
		%	\)
		%	be a scaling,
		and let \(A\subseteq X\). Then
		\[
		%\Scl
		\ord_H(A)\leq %\Scl
		\ord_P(A) \leq %\overline{\Scl}
		\overline{\ord}_B A \qquad \text{and} \qquad 	%\Scl
		\ord_H(A)\leq  %\underline{\Scl}
		\underline{\ord}_B A \leq %\overline{\Scl}
		\overline{\ord}_B A.
		\]
	\end{theorem}
	
	Now, we consider a Borel measure \(\mu\)   on a metric space \((X,d)\) and recall the notion of local orders of $\mu$ introduced in \cite[Definition 1.6]{helfter2025scales}.  
	For the order scaling $\ord=(\ord_h)_{h>0}$ %For  
	and \(x\in X\), the lower and upper local orders of \(\mu\) at \(x\) are defined respectively by
	\[
	\underline{\ord}_{\mathrm{loc}}\mu(x)
	:=
	\sup
	\left\{
	h>0:
	\lim_{\varepsilon\downarrow0}
	\frac{\mu(B(x,\varepsilon))}
	{\ord_h(\varepsilon)}
	=0
	\right\}
	\]
	and
	\[
	\overline{\ord}_{\mathrm{loc}}\mu(x)
	:=
	\inf \left\{
	h>0:
	\lim_{\varepsilon\downarrow0}
	\frac{\mu(B(x,\varepsilon))}
	%{\scl_h(\varepsilon)}
	{\ord_h(\varepsilon)}
	=+\infty
	\right\}.
	\]
	If
	\(
	%\underline{\Scl}_{\mathrm{loc}}\mu(x)
	\overline{\ord}_{\mathrm{loc}}\mu(x)
	=
	%\overline{\Scl}_{\mathrm{loc}}\mu(x),
	\underline{\ord}_{\mathrm{loc}}\mu(x)
	\),
	their common value is denoted by
	\(
	%\Scl_{\mathrm{loc}}\mu(x)
	\ord_{\mathrm{loc}}\mu(x)
	\)
	and is called the local order of \(\mu\) at \(x\). 
	Local orders describe the pointwise concentration of a measure. They are not only of independent interest
	from a probabilistic point of view but also serve as a  useful tool for studying the fractal properties of spaces.
	
	Let \(\mu\) be a Borel probability measure on a metric space
	\((X,d)\).  The lower and upper
	Hausdorff orders of \(\mu\) are defined in  \cite{helfter2025scales} respectively by
	\[
	%\Scl_{H}\mu
	\ord_{H}\mu
	:=
	\inf_{A\in\mathcal{B}(X)}
	\left\{
	%\Scl_{H}A:\mu(A)>0
	\ord_{H}A:\mu(A)>0
	\right\},
	\qquad
	%\Scl_{H}^{*}\mu
	\ord_{H}^{*}\mu
	:=
	\inf_{A\in\mathcal{B}(X)}
	\left\{
	%\Scl_{H}A:\mu(X\setminus A)=0
	\ord_{H}A:\mu(X\setminus A)=0
	\right\},
	\]
	and  the lower and upper packing orders are defined respectively by
	\[
	%\Scl_{P}\mu
	\ord_{P}\mu
	:=
	\inf_{A\in\mathcal{B}(X)}
	\left\{
	%\Scl_{P}A:\mu(A)>0
	\ord_{P}A:\mu(A)>0
	\right\},
	\qquad
	%\Scl_{P}^{*}\mu
	\ord_{P}^{*}\mu
	:=
	\inf_{A\in\mathcal{B}(X)}
	\left\{
	%\Scl_{P}A:\mu(X\setminus A)=0
	\ord_{P}A:\mu(X\setminus A)=0
	\right\},
	\]
	where \(\mathcal B(X)\) denotes the Borel \(\sigma\)-algebra of \(X\).

	The following theorem characterizes the lower and upper
	Hausdorff and packing orders of a measure in terms of
	its lower and upper local orders; see
	\cite[Theorem~B]{helfter2025scales}.
	% \cite[Theorem~B]{helfter2025scales}.

	\begin{theorem}
		\label{thm:measure-scales-local-scales}
		Let \(\mu\) be a Borel probability measure on a metric space
		\((X,d)\).
		Then
		\[
		%\Scl_H\mu
		\ord_H\mu
		=
		\operatorname*{ess\,inf}_{x\in X}
		%\underline{\Scl}_{\mathrm{loc}}\mu(x),
		\underline{\ord}_{\mathrm{loc}}\mu(x),
		\qquad
		%\Scl_H^{*}\mu
		\ord_H^{*}\mu
		=
		\operatorname*{ess\,sup}_{x\in X}
		\underline{\ord}_{\mathrm{loc}}\mu(x),
		\]
		\[
		\ord_P\mu
		=
		\operatorname*{ess\,inf}_{x\in X}
		\overline{\ord}_{\mathrm{loc}}\mu(x),
		\qquad
		\ord_P^{*}\mu
		=
		\operatorname*{ess\,sup}_{x\in X}
		\overline{\ord}_{\mathrm{loc}}\mu(x).
		\]
		Here the essential infima and suprema are taken with respect to
		\(\mu\).
	\end{theorem}
	In particular, if
	\(
	\ord_{\mathrm{loc}}\mu(x)=s\)
	for \(\mu\)-almost every \(x\),
	then
	\[
	\ord_H\mu
	=
	\ord_H^{*}\mu
	=
	\ord_P\mu
	=
	\ord_P^{*}\mu
	=
	s.
	\]
	For the classic dimensional case,  the Hausdorff dimensions of a measure in terms of its local dimensions were characterized in \cite{fan1994dimensions}, while the corresponding packing dimensional characterizations were obtained independently by Heurteaux \cite{heurteaux1998estimations} and Tamashiro \cite{tamashiro1995dimensions}.

	\medskip

	\subsection{Multifractal formalism}
	
	We recall the level sets and multifractal spectra associated with the
	order scaling \eqref{eq:order-scaling}, introduced  in \cite[Definition~2.11]{fanhelfter2026}. This framework will later
	be applied to the Gaussian measures considered in this paper.

	Let \(\mu\) be a  Borel measure on a metric space \((X,d)\).
	The lower and upper local orders of $\mu$  naturally give rise to the following level sets. For $h>0$, let
	\[
	\underline{E}_{\mu}^{\ord}(h)
	:=
	\left\{
	x\in X:
	\underline{\ord}_{\mathrm{loc}}\mu(x)=h
	\right\},
	\qquad
	\overline{E}_{\mu}^{\ord}(h)
	:=
	\left\{
	x\in X:
	\overline{\ord}_{\mathrm{loc}}\mu(x)=h
	\right\}.
	\]
	The exact level set is defined by
	\[
	E_{\mu}^{\ord}(h)
	:=
	\underline{E}_{\mu}^{\ord}(h)
	\cap
	\overline{E}_{\mu}^{\ord}(h)
	=
	\left\{
	x\in X:
	\ord_{\mathrm{loc}}\mu(x)=h
	\right\}.
	\]
	The corresponding multifractal spectra are defined by
	\[
	\underline{f}_{\mu}^{\ord}(h)
	:=
	\ord_H\!\left( \underline{E}_{\mu}^{\ord}(h) \right),
	\qquad
	\overline{f}_{\mu}^{\ord}(h)
	:=
	\ord_H\!\left(
	\overline{E}_{\mu}^{\ord}(h)\right),
	\qquad
	f_{\mu}^{\ord}(h)
	:=
	\ord_H\!\left(E_{\mu}^{\ord}(h)\right).
	\]
	Each spectrum is assigned the value \(-\infty\) whenever its corresponding level set is empty.

	These definitions can be viewed as analogues of the classical level sets and fine multifractal spectra.
	Since we only consider the order scaling \eqref{eq:order-scaling}  in the present paper, we henceforth omit the
	superscript $\ord$ from all the notation.

	We now recall the following mass distribution principle, which is  a key tool in multifractal analysis.  Let $(X,d)$ be a metric space and let $ \mathcal{M}^1 ( A) $ be 
	the set of Borel probability measures supported on a Borel subset $A\subset X$.
	
	\begin{theorem}[{\cite[Corollary 1.2]{fanhelfter2026}}]
		\label{thm:mass-distribution-exact-level}
		Let \(\mu\) be a Borel probability measure on a metric space
		\((X,d)\).
		For \(h>0\), let
		\(
		\nu\in\mathcal{M}^{1}\!\left(E_{\mu}(h)\right)
		\).
		Then
		\[
		\ord_H E_\mu(h)
		\ge
		\ord_H^{*}\nu
		\ge
		\ord_H\nu.
		\]
		In particular, if there exists \(s>0\) such that
		\(
		\ord_{\mathrm{loc}}\nu(x)=s\)
		for \(\nu\)-almost every \(x\),
		then
		\[
		\ord_H E_\mu(h)\ge s.
		\]
	\end{theorem}

	This theorem provides a useful strategy for us to obtain  lower bounds for the Hausdorff order of the level sets
	$E_\mu(h)$ associated with the target measure $\mu$. Indeed, for a given $h>0$ and a desired lower bound $s=s(h)>0$, it suffices to construct an
	auxiliary probability measure $\nu$, depending on $h$ and $s$, such that $\nu(E_\mu(h))=1$ and
	$\ord_H\nu=s$. Theorem~\ref{thm:mass-distribution-exact-level} then yields the desired lower bound $\ord_H E_\mu(h)\geq s$.
	
	\section{Preliminaries on Gaussian measures}\label{sec:Preliminaries-Gaussian-measures}

	In this section, we recall the definition and some basic properties of Gaussian measures on Hilbert spaces, and investigate their Hausdorff and packing orders. We then introduce the associated Cameron--Martin space and energy, which play a fundamental role in the multifractal analysis of Gaussian measures.

	\subsection{Gaussian measures on Hilbert spaces}\label{sec:Gaussian-measures-definition}
	
	%In this subsection, 
	We shall first recall the definition of Gaussian measures on Hilbert spaces and some basic properties of the associated covariance operators; see \cite{Bogachev1998,DLL1998,kuelbs1993metric,KLL1994,li1999approximation,lifshits1995,lifshits2012lectures}. We then introduce the class of Gaussian measures that will be the main focus of this paper.

	Let $\mathcal{H}$ be an infinite dimensional real separable  Hilbert space with inner product $\langle\cdot,\cdot\rangle_\mathcal{H}$ and norm $\|\cdot\|_\mathcal{H}$.
	A Borel probability measure $\mu$ on $\mathcal{H}$ is said to be {\em Gaussian} if, for every $h\in \mathcal{H}$, the map $x\mapsto\langle x,h\rangle_\mathcal{H}$ has a
	possibly degenerate normal distribution under $\mu$. Recall that the  covariance of the Gaussian measure \(\mu\), denoted by $ R_\mu$,  is a bilinear form.    By the Riesz representation theorem, it induces a unique positive self-adjoint operator \(Q_\mu:\mathcal{H} \to \mathcal{H}\)  such that 
	\[
	\langle Q_\mu h,k\rangle_{\mathcal H}
	= R_{\mu}(h,k), \qquad \text{for every } h,k \in   \mathcal{H}.
	\]
	We call \(Q_\mu\) the {\em covariance operator} of \(\mu\). Equivalently,
	\begin{equation}\label{eq:covariance-operator}
		Q_\mu
		=\int_{\mathcal{H}} (x-m)\otimes(x-m) \d \mu(x),
	\end{equation}
	where $m:= \int_{\mathcal{H}} \, x  \d \mu(x) $ denotes the mean of $\mu$, and the notation $x\otimes y$  for $x,y\in \mathcal{H}$ denotes the rank-one operator on $\mathcal{H}$ defined by $(x\otimes y)h=\langle h,y\rangle_{\mathcal H} \,x $ for every $h\in \mathcal{H}$. The Gaussian measure $\mu$ is said to be {\em  centred} if $m=0$.
	Note that $ Q_\mu$ is positive, since
	$
	\langle Q_\mu h,h\rangle_{\mathcal H}
	=
	\int_{\mathcal H}
	|\langle x-m,h\rangle_{\mathcal H}|^2\d \mu(x)
	\geq 0
	$
	for every $h\in\mathcal H$. It also belongs to the \emph{trace class}. Indeed, for any orthonormal basis $(f_n)_{n\geq 1}$ of $\mathcal H$, Tonelli's theorem and Parseval's identity yield
	\[
	\sum_{n=1}^{\infty}
	\langle Q_\mu f_n,f_n\rangle_{\mathcal H}
	=
	\int_{\mathcal H}\|x-m\|_{\mathcal H}^2\d\mu(x)
	<\infty.
	\]
	%%%

	We restrict our attention to  \emph{non-degenerate} Gaussian measures	$\mu$, that is, measures with full support $ \supp \mu = \mathcal{H}$. Note that  this is  equivalent to $Q_\mu$ being positive definite.

	For a non-degenerate Gaussian measure $\mu$ on $\mathcal{H}$,  the \emph{spectral counting function} $ N_\mu$ of $Q_\mu $  is defined  by 
	\begin{equation*}
		N_\mu ( t)  :=  \sum_{  \lambda \ge t } \dim \Ker \left( Q_\mu - \lambda \,\Id_{\mathcal H} \right) =  \#\left\{
		n\ge1:\lambda_n \ge t
		\right\} <\infty \quad ( t > 0) , 
	\end{equation*}
	where $(\lambda_n)_{n\geq 1}$ are the eigenvalues of $Q_\mu$, arranged in non-increasing order and counted with multiplicity.
	The spectral counting function is a well known and studied  quantity in  Borel functional calculus, for instance, for  non-commutative harmonic oscillators;  see~\cite{MalaguttiParmeggiani2024,Parmeggiani2010}.

	Let us define the \emph{lower and upper power decays} of $ \mu$ by 
	\begin{equation*}
		\underline{d} (\mu) :=  \liminf_{ t\downarrow 0} \frac{-\log t  }{\log N_\mu (t)}  \qand \overline{d} (\mu) :=  \limsup_{ t \downarrow 0} \frac{-\log t }{\log N_\mu (
			t)}    .
	\end{equation*}
	If they coincide, we  denote their common value by $ d(\mu)$  and say that $\mu$ has well defined power decay. 
	Since  $ N_\mu (t) < \infty$ for every $t > 0$,   we can express the power decays more simply in terms of the eigenvalues $(\lambda_n)_{n\geq 1}$ in the following. 
	
	\begin{lemma}\label{lem:spectral-power-decay}
		Assume that  $\mu$ is a non-degenerate Gaussian measure  on the  real separable infinite dimensional Hilbert space $\mathcal{H}$. Then, the power decays of $ \mu$ are given by the  formulae
		\[ 
		\underline{d}(\mu)
		=
		\liminf_{n\to\infty}
		\frac{-\log\lambda_n}{\log n} 	
		\qand 
		\overline{d}(\mu)
		=
		\limsup_{n\to\infty}
		\frac{-\log\lambda_n}{\log n}.
		\]
	\end{lemma} 
	
	\begin{proof}
		The assumptions  on  $\mu$ and $\mathcal{H}$ imply that the sequence $(\lambda_n)_{n\geq 1}$ of eigenvalues of $Q_\mu$ verifies
		\[
		\lambda_1\geq\lambda_2\geq\cdots>0,
		\qquad \text{ and} \qquad
		\lambda_n \rightarrow 0 \quad \text{as }  n \uparrow \infty.
		\]
		We can then denote by $ \sigma_1  > \sigma_2  > \dots > 0 $ the distinct eigenvalues of $ Q_\mu$ and denote by $  m_j \ge 1 $  the multiplicity of $\sigma_j$. For $ k \ge 1$, set 
		\[
		M_k := \sum_{ j\le k} m_j . 
		\]
		For every $ n, k \ge 1$, observe that  $ \lambda_n= \sigma_k$ whenever $  M_{k-1}<n\leq M_k$,  with the convention $M_0:=0$. 
		Moreover,  $ N_\mu (t) = M_k$ whenever $ \sigma_{k+1} < t\le \sigma_{k}$. Consequently, for $k\geq2$, %\sout{for \( \sigma_{k+1} <t^2\leq \sigma_k\),} 
		we have
		\[
		\frac{-\log \sigma_k}{\log M_k}
		\leq
		\frac{-\log t}{\log N_\mu(t)}
		<
		\frac{-\log \sigma_{k+1}}{\log M_k}, \qquad  \forall t\in \left( \sigma_{k+1}, \sigma_{k}\right].
		\]
		We directly deduce that 
		\[
		\underline{d}(\mu) 
		=
		\liminf_{k\to\infty}
		\frac{-\log \sigma_k}{\log M_k}
		=
		\liminf_{n\to\infty}
		\frac{-\log\lambda_n}{\log n} 
		\qand 
		\overline{d}(\mu) 
		=
		\limsup_{k\to\infty}
		\frac{-\log \sigma_{  k +1 }}{\log M_k}
		=
		\limsup_{n\to\infty}
		\frac{-\log\lambda_n}{\log n} 
		\]
		from the definitions of the limit superior and limit inferior. This ends the proof. 
	\end{proof}
	
	This lemma ensures that $d(\mu)$ can indeed be
	expressed explicitly in the form given in
	\eqref{assumption}.

	\subsection{Hausdorff and packing orders of Gaussian measures}\label{sec:small-centred-mu}

	Let $\mathcal H$ be an infinite dimensional real separable
	Hilbert space. 
	We shall determine the Hausdorff and packing orders of Gaussian measures $\mu$ on $\mathcal{H}$ satisfying the assumption \eqref{assumption}. More precisely, we derive their almost-sure local orders. 
	Moreover, the local order of $\mu$ at the  mean $m:= \int_{\mathcal{H}} \, x  \d \mu(x) $  is also obtained. 
	We may assume $m=0$ forever, since translations do not change the power decay of $\mu$ or the orders of its random small ball probabilities.
	
	For $x\in\mathcal H$ and $r>0$, denote by
	$
	B_{\mathcal H}(x,r)
	:=\{y\in\mathcal H:\|y-x\|_{\mathcal H}\leq r\}
	$
	the closed ball in $\mathcal H$ centred at $x$ with
	radius $r$. We simply write $B(x,r)$ when the
	underlying space is clear from the context.  We state the main results in this subsection as follows.
	
	\begin{theo} 
		\label{thm:almost-sure-local-order}
		Let $\mathcal{H}$ be an infinite dimensional real separable Hilbert space, and let $\mu$ be a  non-degenerate Gaussian measure on $\mathcal{H}$  with power decay $d(\mu)\in (1,\infty)$. We have
		\begin{equation}\label{eq:order-mu}
			\ord_H \mu = \ord_P \mu = \frac{2}{d(\mu) - 1}.
		\end{equation}
		More precisely,
		\begin{equation}\label{eq:almost}
			\ord_\loc \mu (x)=	\lim_{r\downarrow 0}\frac{ \log \log \frac{1}{\mu(B(x, r)) }} {-\log r}= \frac{2}{d(\mu) -1}, \qquad \text{for }\, \mu\text{-a.e. }\, x \in \mathcal{H}.
		\end{equation}
		Moreover, the local order of $\mu$ at the mean $m$ is also given by the same value
		\begin{equation}\label{eq:origin}
			\ord_{\loc} \mu(m)=\frac{2}{d(\mu) -1}.
		\end{equation}
	\end{theo}

	Consider Gaussian measures on $ \ell^2 (\N)$  of the form 
		\[ \mu _\alpha := \bigotimes_{n\geq1} N (0, n^{ -2\alpha} ) , \qquad \text{for }\alpha > 1/2 .\] 
		Note that obviously these measures verify $ d ( \mu_\alpha) = 2 \alpha  $. We shall first  prove Theorem~\ref{thm:almost-sure-local-order}  for such measures and deduce the result for general Gaussian measures using the following construction. 
		
		For a general Gaussian measure $\mu$, recall that $(\lambda_n)_{n\geq1}$  denotes its eigenvalues in non-increasing order and  $(f_n)_{ n \ge 1} $ is a corresponding orthonormal basis of eigenvectors.  
		The  definition of  the power decay $d(\mu)$ in \eqref{assumption} shows that 
	for every $ \varepsilon \in ( 0 , d(\mu)/2-1/2) $, there exists a constant $  1 \le M_\varepsilon < \infty$ such that for every integer $n\geq1$, 
	\begin{equation} \label{eq:transform}
		n^{d(\mu)/2-\varepsilon} \sqrt{\lambda_n} < M_\varepsilon  \,\qand\, n^{d(\mu)/2 + \varepsilon} \sqrt{\lambda_n } > M_\varepsilon^{-1}.
	\end{equation} 
	%	Recall that $\mu_\alpha=\bigotimes_{n\ge1}N(0, n^{-2\alpha})$ is the Gaussian measure on the Hilbert space $\ell^2(\mathbb N)$ for each $\alpha>1/2$.
	These inequalities in \eqref{eq:transform} suggest that  we can
	compare the Hausdorff and packing orders of $\mu$ on $\mathcal{H}$ with those of the auxiliary Gaussian measures $\mu_{d(\mu)/2-\varepsilon}$ and $\mu_{d(\mu)/2+\varepsilon}$ on $\ell^2(\mathbb N)$.  We can achieve this comparison by applying \cite[Lemma~3.1]{helfter2025}. The key is to  construct two bounded linear maps yielding the desired  pushforward relations among the measures $\mu$, $\mu_{d(\mu)/2-\varepsilon}$ and $\mu_{d(\mu)/2+\varepsilon}$. These maps are defined via  coordinate transformations with respect to the eigenbasis $(f_n)_{n\geq1}$ of  $Q_\mu$  on $\mathcal{H}$ and the standard orthonormal basis $(e_n)_{n\geq1}$ of $\ell^2(\mathbb{N})$. We define them as follows:
	\begin{equation}\label{eq:def-i0ta-pi}
		\iota_\varepsilon \colon \begin{array}{ccc}
			\ell^2(\mathbb{N}) & \to & \mathcal{H} \\
			(\omega_n)_{n \geq 1} & \mapsto & \displaystyle \sum_{n \ge 1} \omega_n \sqrt{\lambda_n}\, n^{d(\mu)/2-\varepsilon} f_n
		\end{array}
		\qand 
		\pi_\varepsilon \colon \begin{array}{ccc}
			\mathcal{H} & \to & \ell^2(\mathbb{N})  \\
			x & \mapsto &  \left(    \frac{\langle x , f_n \rangle_{\mathcal{H}}}{ \sqrt{\lambda_n}\, n^{d(\mu)/2 + \varepsilon} } \right)_{  n \ge 1 }  . 
		\end{array}
	\end{equation}
	Observe that, for every $ \omega \in \ell^2 (\N)$ and $ x \in \mathcal{H} $, one has
	\[       \| \iota_\varepsilon (\omega) \|_{\mathcal{H}} \le   M_\varepsilon \| \omega\|_{\ell^2(\N)} \qand   \| \pi_\varepsilon (x) \|_{\ell^2 (\N) } \le  M_\varepsilon \| x\|_{\mathcal{H}} .    \]
	These maps give the following pushforward relations:
	\begin{equation} \label{eq:pushforward-relation}
		\mu = (\iota_\varepsilon)_\ast \mu_{d(\mu)/2-\varepsilon} \qand  \mu_{d(\mu)/2+\varepsilon} = (\pi_\varepsilon)_\ast \mu.
	\end{equation}
	
	Combining \cite[Lemma~3.1]{helfter2025} with Theorem~\ref{thm:measure-scales-local-scales}, we obtain the following comparison lemma.
	
	\begin{lemma}\label{lem:compare-mu} 
		Let $\mu$ be the centred measure  in
		Theorem~\ref{thm:almost-sure-local-order}. Let  $0<\varepsilon<d(\mu)/2-1/2$. Then for every $\omega\in \ell^2(\N) $ and $ x \in \mathcal{H} $, we respectively have
		\begin{equation}\label{eq:compare-iota}
			\underline{\ord}_\loc \, \mu\left(\iota_\varepsilon(\omega)\right)  \leq  \underline{\ord}_\loc \, \mu_{ d(\mu)/2 - \varepsilon} (\omega) \qand \overline{\ord}_\loc \, \mu\left(\iota_\varepsilon(\omega)\right)  \leq  \overline{\ord}_\loc \, \mu_{ d(\mu)/2 - \varepsilon} (\omega) 
		\end{equation}
		and 
		\begin{equation}\label{eq:compare-pi}
			\underline{\ord}_\loc \, \mu_{ d(\mu)/2 + \varepsilon} \left(\pi_\varepsilon(x)\right)  \leq \underline{\ord}_\loc \, \mu(x) \qand  \overline{\ord}_\loc \, \mu_{ d(\mu)/2 + \varepsilon} \left(\pi_\varepsilon(x)\right)  \leq \overline{\ord}_\loc \, \mu(x).
		\end{equation}
		Furthermore, 
		\begin{equation*}%\label{eq:pp}
			\ord_H \mu_{ d(\mu)/2 +  \varepsilon } \le \ord_H   \mu \le  \ord_H \mu_{ d(\mu)/2 -   \varepsilon}  \qand \ord_P \mu_{ d(\mu)/2 +  \varepsilon } \le \ord_P   \mu \le \ord_P  \mu_{ d(\mu)/2 -   \varepsilon} .
		\end{equation*}
	\end{lemma}

	By the preceding, the proof of Theorem \ref{thm:almost-sure-local-order} reduces to determining the Hausdorff and packing orders of Gaussian measures $\mu_\alpha$ on $\ell^2(\N) $ for $\alpha>1/2$. More precisely, it suffices to show that  
		\begin{equation}	\label{eq:local}
			\ord_\loc \, \mu_\alpha (\omega)=\lim_{r\downarrow0} \frac{ \log \log \frac{1}{\mu_\alpha(B(\omega, r)) }} {-\log r}= \frac{2}{2\alpha -1},\qquad \text{for } \mu_\alpha\text{-a.e. } \omega\in \ell^2(\N).
	\end{equation}
	We point out that \eqref{eq:local} is  directly implied by Sytaja's formula and   a theorem of  Dereich and Lifshits.  Sytaja in~\cite{Sytaja1974} studied the asymptotic behaviour
	of Gaussian small ball probabilities in Hilbert spaces. In
	particular, in our language, her formula yields the order of the centred small ball
	quantity \(-\log\mu_\alpha(B(0,r))\). Dereich and
	Lifshits \cite{dereichproba05} showed that the randomly centred
	quantity \(-\log\mu_\alpha(B(\omega,r))\)  has the same asymptotic order for
	\(\mu_\alpha\)-almost every \(\omega\in \ell^2(\N) \). We now recall these two results in turn.

	Sytaja's formula for small ball asymptotics \cite{Sytaja1974} is given in implicit form. We first introduce some notation needed to state the formula. 
	Let $(\sigma_n)_{n\ge1}$ be a sequence of positive numbers satisfying
	\(
	\sum_{n=1}^{\infty}\sigma^2_n < \infty .
	\)
	Let $(\xi_n)_{n\ge1}$ be a sequence of i.i.d. $N(0,1)$ variables. Define the random variable
	\[
	S := \sum_{n=1}^{\infty} \sigma^2_n \xi_n^2 .
	\]
	The  asymptotics of $P(S\leq r^2)$ can be expressed implicitly in terms of the  function $\psi:[0,\infty)\longrightarrow[0,\infty)$ given by
	\[
	\psi(t):=\frac12\sum_{n=1}^{\infty}
	\log\bigl(1+2t\sigma^2_n\bigr), \qquad \forall t\in[0,\infty).
	\]
	It is a strictly  increasing and strictly concave function with $\psi(0)=0$ and $\psi(+\infty)=+\infty$, and \[\psi'(t)= \sum_{n=1}^{\infty} \frac{\sigma^2_n}{1+2t\sigma^2_n} ,\qquad \psi''(t)
	=
	-2\sum_{n=1}^{\infty}
	\frac{\sigma^4_n}
	{(1+2t\sigma^2_n)^2}.\]
	
	We now recall Sytaja's formula \cite[formula (20)]{Sytaja1974}, which is derived by applying the inversion formula for the Laplace transform of $S$; see also \cite[p.~265]{lifshits1995}. The notation $f(r)\sim g(r)$ as $r\downarrow 0$ means that $\lim_{r\downarrow 0}f(r)/g(r)=1$. 		
	\begin{proposition}[Sytaja]
		\label{prop:sytaja}
		Let $(\sigma_n)_{n\ge1}$ be a positive sequence satisfying
		\(
		\sum_{n=1}^{\infty}\sigma^2_n< \infty .
		\) Then
		\[
		P\!\left(S\le r^2\right)
		\sim \frac{\exp\{tr^2-\psi(t)\}}{\sqrt{-2\pi t^2\psi''(t)}}
		\qquad\text{as }r\downarrow0,
		\]
		where  $t=t(r)$ is  the unique real solution of $r^2 = \psi'(t)$, namely
		\(
		r^2=\sum_{n=1}^{\infty}\frac{\sigma^2_n}{1+2t\sigma^2_n}.
		\)
	\end{proposition}
	
	Li and Linde~\cite{LiLinde93} extended
	Sytaja's formula  to small balls centred at any
	fixed point, using the same Laplace inversion formula as Sytaja. They established a necessary and sufficient condition
	for the corresponding asymptotic behaviour of the small ball
	probability to hold, which substantially relaxes the
	requirement on the saddle point.  Fix $\omega=(\omega_n)_{n\geq1}\in\ell^2(\mathbb N)$. Define the shift term
	\[
	\rho_\omega(t):=
	\sum_{n=1}^{\infty}
	\frac{t\omega_n^2}{1+2t\sigma_n^2},
	\qquad \text{for  } t\geq0.
	\]
	\begin{proposition}[{\cite[Corollary~3.4]{LiLinde93}}]
		\label{prop:sytaja-shift}
		Let $(\sigma_n)_{n\ge1}$ be a positive sequence satisfying \(
		\sum_{n=1}^{\infty}\sigma^2_n < \infty .
		\)
		Fix $\omega=(\omega_n)_{n\geq1}\in\ell^2(\mathbb N)$. 
		Then, 
		\begin{equation}
			\label{eq:asymptotic-formula}
			P\!\left(\sum_{n=1}^{\infty}(\sigma_n\xi_n-\omega_n)^2\le r^2\right)
			\sim
			\frac{\exp\{tr^2-\psi(t)-\rho_\omega(t)\}}
			{\sqrt{-2\pi t^2\bigl(\psi''(t)+\rho_\omega''(t)\bigr)}}
			\qquad\text{as }r\downarrow0
		\end{equation}
		if and only if  $t=t(r)>0$ satisfies
		\begin{equation}
			\label{eq:saddle-relaxed}	
			\lim_{r\downarrow0}
			\frac{r^2-\psi'(t)-\rho_\omega'(t)}
			{\sqrt{-\psi''(t)-\rho_\omega''(t)}}
			=0.
		\end{equation}
		
	\end{proposition}

	A natural choice for $t=t(r)>0$ is the saddle point satisfying $r^2=\psi'(t)+\rho_\omega'(t)$, for which Li and Linde \cite{LiLinde93} showed that the asymptotic formula \eqref{eq:asymptotic-formula} holds.
	Using suitable estimates, they further relaxed the requirement on the parameter $t$ to the necessary and sufficient condition \eqref{eq:saddle-relaxed} for \eqref{eq:asymptotic-formula} to hold. Moreover, when $\omega=0$, we have $\rho_0\equiv0$, and the
	asymptotic formula \eqref{eq:asymptotic-formula} with $r^2=\psi'(t)$ reduces to
	Sytaja's formula in Proposition~\ref{prop:sytaja}.

	To derive the   small ball  asymptotics for the Gaussian measure \(\mu_\alpha\) with $\alpha>\frac12$, we apply Proposition \ref{prop:sytaja}  with
	$\sigma_n=n^{-\alpha}$ to obtain the following theorem.

	\begin{theorem} [{[\citealp[p.~269]{lifshits1995}; \citealp[Example~4.1]{DLL1998}]}]
		\label{thm:small-ball-polynomial}
		Let \(\mu_\alpha=\bigotimes_{n\ge1}N(0, n^{-2\alpha})\), $\alpha>\frac12$.
		Then there exist constants $0<c_1\le c_2<\infty$ such that for all sufficiently
		small $r>0$,
		\[
		\exp(-c_2 r^{-2/(2\alpha-1)})
		\le
		\mu_\alpha(B(0,r))
		\le
		\exp(-c_1 r^{-2/(2\alpha-1)}).
		\]
	\end{theorem}

	Note that sharper small ball asymptotics, including the explicit leading
	constants in the exponent, are known in this exact power-law case;
	see \cite[p.~269]{lifshits1995} and
	\cite[Example~4.1]{DLL1998}. Since the precise values of these
	constants are not needed below, the two-sided estimate above is
	sufficient for our purposes.

	Let \(\mu\) be a centred Gaussian Borel probability measure on a
	separable Hilbert space \(\mathcal{H}\) (or even a Banach space). For \(r>0\), set
	\[
	\varphi(r)
	:=
	-\log\mu(B(0,r)),
	\qquad
	\ell_r(x)
	:=
	-\log\mu(B(x,r)), \quad \text{for } x \in \mathcal{H}.
	\]
	The following result is due to Dereich and Lifshits \cite[Remark 2.2]{dereichproba05}.   They showed that the asymptotics of $\ell_r(x)$ at random centres $x\in \mathcal{H}$ can be determined from those of $\varphi(r)$ almost surely.

	\begin{theorem}
		\label{thm:Dereich-Lifshits}
		Suppose that there exists a constant
		\(0<\theta<\infty\) such that for all sufficiently small \(r>0\),
		\begin{equation}\label{eq:phi-centred}
			\varphi(r)
			\le
			\theta\,\varphi(2r).
		\end{equation}
		Then for $\mu$-almost every $x\in \mathcal H$, there exist $c>0$ and $r_0:=r_0(x)$ such that  
		\[ \varphi(r) \leq \ell_r(x) \leq c \theta\varphi(r), \qquad \text{for } \,0<r<r_0.\]
		
	\end{theorem}

	In the proof below, we specialize the preceding notation to \(\mu=\mu_\alpha\). Thus, for $r>0$,
	\[
	\varphi(r):=-\log\mu_\alpha(B(0,r)),
	\qquad
	\ell_r(\omega):=-\log\mu_\alpha(B(\omega,r)), \qquad \text{for } \omega \in \ell^2(\N).
	\]
	We now combine the preceding results to complete the proof of Theorem~\ref{thm:almost-sure-local-order}. 
	
	\begin{proof}[Proof of Theorem \ref{thm:almost-sure-local-order}]
		We start by proving Theorem~\ref{thm:almost-sure-local-order}   in the case of $ \mu =  \mu_\alpha$, that is, showing \eqref{eq:local}.
		Theorem \ref{thm:small-ball-polynomial} shows that there exist constants $a_1,a_2,r_1>0$ such that
		\begin{equation*}
			\label{eq:centred-small}
			a_1 r^{-2/(2\alpha-1)}
			\le
			\varphi(r)
			\le
			a_2 r^{-2/(2\alpha-1)},
			\qquad \text{for }0<r<r_1.
		\end{equation*}
		Clearly, \eqref{eq:phi-centred} is satisfied. So, Theorem \ref{thm:Dereich-Lifshits} implies that there exist constants $0<c, \theta<\infty$ such that 
		\[
		a_1 r^{-2/(2\alpha-1)}\le \ell_r(\omega) \leq c\theta	a_2 r^{-2/(2\alpha-1)}\qquad \text{as }
		r\downarrow0 \quad \text{for }\mu_\alpha\text{-a.e. } \omega.
		\]
		This proves \eqref{eq:local}.

		We now  provide the local order  for a general $\mu$ at $\mu$-almost every point. Without loss of generality, we may assume that $\mu$ is centred, since translation preserves its power decay and local orders under the corresponding translation of points. Fix $0<\varepsilon<d(\mu)/2-\frac12$.  Recall that the measures $\mu_{d(\mu)/2-\varepsilon}$ and $\mu_{d(\mu)/2+\varepsilon}$ satisfy the pushforward relations in \eqref{eq:pushforward-relation}. Applying \eqref{eq:local} to $\mu_{d(\mu)/2-\varepsilon}$ and  $\mu_{d(\mu)/2+\varepsilon}$, together with the second inequality in \eqref{eq:compare-iota} and the first inequality in \eqref{eq:compare-pi}, respectively, we obtain the following upper and lower bounds for the local orders:
		\begin{equation*}%\label{eq:l-u}
			\frac{2}{d(\mu)+2\varepsilon-1}
			\le
			\underline{\ord}_{\mathrm{loc}}\mu(x)
			\le
			\overline{\ord}_{\mathrm{loc}}\mu(x)
			\le
			\frac{2}{d(\mu)-2\varepsilon-1} \quad
			\text{for }\mu\text{-a.e.} \ x \in \mathcal{H}.
		\end{equation*}
		Letting $\varepsilon\downarrow0$ yields \eqref{eq:almost}. Hence,  \eqref{eq:order-mu} follows directly from Theorem \ref{thm:measure-scales-local-scales}.
		
		It remains to prove the local order of $\mu$ at the origin.
		By Theorem~\ref{thm:small-ball-polynomial}, we also have
		\[
		\ord_{\loc}\,\mu_\alpha(0)=\frac{2}{2\alpha-1},\qquad \forall \alpha>\frac12.
		\]
		Applying \eqref{eq:compare-iota} and \eqref{eq:compare-pi} in Lemma \ref{lem:compare-mu} at the origins of $\ell^2(\mathbb N)$ and $\mathcal H$ respectively and letting $\varepsilon\downarrow0$ yields \eqref{eq:origin}. 
	\end{proof}
	
	We conclude this subsection with Anderson's inequality, which compares the Gaussian probabilities of balls centred at the origin with those of balls centred at arbitrary points.
	
	\begin{theorem}[{\cite[Theorem 1]{Anderson1955}}]\label{thm:anderson}
		Let $\mu$ be a centred Gaussian measure on
		a  Hilbert space
		$\mathcal H$. For every $x\in\mathcal H$ and $r>0$, one has
		\[
		\mu(B(x,r))
		\le\mu(B(0,r)).
		\]
	\end{theorem}
	
	In particular, note that the above Anderson inequality together  with Theorem~\ref{thm:small-ball-polynomial}  implies that the lower local order of $ \mu_\alpha$ is at least $\frac{2}{2\alpha-1}$. It follows that the level sets $ E_{\mu_\alpha} (h) $ are empty for every $0< h < \frac{2}{2\alpha-1}$.

	\subsection{Cameron--Martin spaces% of Gaussian measures
	}\label{sec:Cameron-Martin-space}

	While small ball probabilities for typical centres were deduced from known results, obtaining the multifractal spectrum  requires a different strategy to obtain the Hausdorff order of the corresponding level sets.   It turns out that Cameron--Martin energy is the right tool to address this problem. While 
	Proposition~\ref{prop:sytaja-shift} provides an asymptotic
	formula for the small ball probability at each fixed centre, applying this formula requires estimating a saddle point
	that depends implicitly on both the radius and the centre. More importantly, understanding the geometric structure of the
	Gaussian measure through its multifractal spectrum requires
	us to focus on the sizes of sets of centres with a prescribed
	local order, rather than on the pointwise asymptotic behaviour
	of small ball probabilities at every centre. 
	The shifted small ball inequalities  of
	Kuelbs, Li and Linde~\cite{KLL1994} offer a way to
	relate the local orders of small ball probabilities to the corresponding Cameron--Martin energy.
	To make this connection precise,
	we first recall the Cameron--Martin space and its
	associated energy; see \cite{Segal1957,cameronmartin1944,lifshits1995,lifshits2012lectures,Bogachev1998} for further details. Throughout this subsection, we consider the non-degenerate Gaussian measure  $\mu$ 
	on the infinite dimensional separable
	real Hilbert space $\mathcal H$.

	The Cameron--Martin space of $\mu$ is defined by
	$$
	H_\mu := \left\{
	y \in \mathcal H : \|y\|_{H_\mu} < \infty
	\right\},
	$$
	where
	$$
	\|y\|_{H_\mu}
	:= \sup \left\{
	\left|\langle a,y\rangle_{\mathcal H}\right| :
	a \in \mathcal H,\,
	\langle Q_\mu a,a\rangle_{\mathcal H} \leq 1
	\right\},
	$$
	and $Q_\mu $ is the covariance operator of $\mu$ defined in \eqref{eq:covariance-operator}.
	We now use the eigenvalues of $Q_\mu$ to give
	a more explicit expression for the Cameron--Martin norm.
	
	Let $(\lambda_n)_{n\geq1}$ be the eigenvalues of $Q_\mu$, arranged in non-increasing order and counted with multiplicity, and let $(f_n)_{n\ge1}$ be a corresponding orthonormal eigenbasis of $\mathcal H$ such that
	\begin{equation*}\label{eq:eigenvalue}
		Q_\mu f_n=\lambda_n f_n,\qquad \forall n\geq1.
	\end{equation*}
	For any $a\in \mathcal{H}$, we can write $a=\sum_{n=1}^\infty a_n f_n $ with $a_n:=\langle a,f_n\rangle_{\mathcal H}$. Hence,
	\[
	\langle Q_\mu a,a\rangle_{\mathcal H}=\sum_{n=1}^\infty \lambda_n a_n^2.\]
	The definition of the Cameron--Martin norm gives 
	\begin{equation*}\label{eq:cm-spectral-norm}
		\|y\|_{H_\mu}^2
		=\sum_{n=1}^{\infty}\frac{y_n^2}{\lambda_n},
		\qquad \forall  y\in\mathcal H.
	\end{equation*}
	Furthermore,  equipped with the inner product
	\[
	\langle x,y\rangle_{H_\mu}
	:=\sum_{n=1}^{\infty}\frac{x_ny_n}{\lambda_n},
	\qquad \forall x,y\in H_\mu,
	\]
	the Cameron--Martin space is a Hilbert space.
	Moreover, the Cameron--Martin theorem also shows that \(H_\mu\) is  the linear
	subspace of admissible shifts \(a\in\mathcal{H}\) for which
	the translated measure \(\mu^a\) is equivalent to \(\mu\), where
	\[
	\mu^a(A):=\mu(A-a), \quad \forall A \in \mathcal B(\mathcal{H}).
	\]
	Here, $\mathcal B (\mathcal{H})$ denotes the Borel \(\sigma\)-algebra of  $\mathcal{H}$.
	Although $\mu(H_\mu)=0$, it is worth noting that
	the space $H_\mu$ is dense in $\mathcal H$ with
	respect to the ambient norm $\|\cdot\|_{\mathcal H}$.
	Then for $x\in\mathcal H$ and $r>0$, we can define the Cameron--Martin energy  by
	\begin{equation*}\label{eq:J(x,r)}
		J_\mu(x,r)
		:=\inf\left\{
		\|y\|_{H_\mu}^2:
		y\in H_\mu,\
		\|m+y-x\|_{\mathcal H}\le r
		\right\},
	\end{equation*}
	where $m:= \int_{\mathcal{H}} \, x  \d \mu(x) $ is the mean of the
	Gaussian measure $\mu$.
	When $\mu$ is centred, this definition reduces to
	\[
	J_\mu(x,r)
	=\inf\left\{
	\|y\|_{H_\mu}^2:
	y\in H_\mu,\
	\|y-x\|_{\mathcal H}\le r
	\right\}.
	\]
	
	Recall that $(\lambda_n)_{n\geq1}$ and
	$(f_n)_{n\geq1}$ denote the eigenvalues and
	the corresponding orthonormal eigenbasis of
	$Q_\mu$, respectively. We point out that the  Cameron--Martin energies associated with 
	$\mu$ and the corresponding diagonal Gaussian
	measure  $\widetilde\mu
	=\bigotimes_{n\ge1} N(0,\lambda_n) $ on $\ell^2(\mathbb N)$ can be linked by the following operators:
	\[
	\begin{aligned}
		T:\quad \mathcal H &\longrightarrow \mathcal H,\\
		x &\longmapsto x-m,
	\end{aligned}
	\qquad \text{and} \qquad
	\begin{aligned}
		U:\quad \mathcal H &\longrightarrow \ell^2(\mathbb N),\\
		x &\longmapsto
		(\langle x,f_n\rangle_{\mathcal H})_{n\geq1}.
	\end{aligned}
	\]
	The following trivial lemma shows that the corresponding energies agree
	under the affine isometry $U\circ T$, thereby simplifying the estimate   of the Cameron--Martin energy in the next section.	
	\begin{lemma}
		\label{lem:cm-energy-invariance}
		With the notation above, for every $x\in\mathcal H$ and $r>0$, we have
		\begin{equation*}\label{eq:cm-energy-invariance}
			J_\mu(x,r)
			%		=J_{\mu_0}(Tx,r)
			=J_{\widetilde\mu}(UTx,r).
		\end{equation*}
	\end{lemma}

	We now recall the following shifted small ball
	inequalities from \cite{VZ2008,KLL1994}, which
	provide estimates of small ball probabilities
	in terms of the Cameron--Martin energy.
	
	\begin{theorem}\label{thm:shifted-small-ball}
		Let $\mu$ be a centred Gaussian measure on
		a  Hilbert space
		$\mathcal H$. For every
		\(x\in \mathcal{H}\) and \(r>0\),   we have
		\begin{equation*}
			\label{eq:KLL}
			\mu\!\left(B\!\left(0,\frac r2\right)\right)
			\exp\!\left(
			-\frac12J_\mu\!\left(x,\frac r2\right)
			\right)
			\le
			\mu(B(x,r))
			\le
			\mu(B(0,r))
			\exp\!\left(
			-\frac12J_\mu(x,r)
			\right).
		\end{equation*}
	\end{theorem}

	\section{Estimates for the Cameron--Martin energy}
	% of Gaussian measures}
\label{sec:energy-general}

Let $(\mathcal{H}, \mu)$ be as stated in Theorem \ref{thm:almost-sure-local-order}.
Recall that 
\begin{equation*}\label{eq:level-set-mu}
	E_{\mu}(h)
	:=
	\left\{
	x\in \mathcal{H}:
	\lim_{r\downarrow0}
	\frac{
		\log\log\frac{1}{\mu(B(x,r))}
	}{
		-\log r
	}
	=h
	\right\}, \quad \text{for } h\geq0.
\end{equation*}
Theorem \ref{thm:almost-sure-local-order} identified the level set $E_\mu\left(\frac{2}{d(\mu)-1}\right)$ as having full $\mu$-measure for $1<d(\mu)<\infty$. We now turn to the exceptional level sets
\[ 
E_{\mu}(h), \qquad \text{for every }\, h>\frac{2}{d(\mu)-1}. 
\] 
Although these sets have zero \(\mu\)-measure, in fact, they are nonempty. To do this, for any Gaussian measure $\nu$  on $\mathcal{H}$  singular with respect to $\mu$,  we want to investigate the asymptotic behaviour of small ball probabilities $\mu(B(x,r))$ as $r\downarrow0$ for $\nu$-almost every $	x\in \mathcal{H}$.  The shifted small ball inequalities in Theorem~\ref{thm:shifted-small-ball} reduce this behaviour to the centred small ball asymptotics already proved in  Theorem~\ref{thm:almost-sure-local-order} and estimates of the corresponding \emph{Cameron--Martin energy}, thereby determining the local orders at these centres. 

In this section, we study the Cameron--Martin energy
associated with a non-degenerate Gaussian measure
$\mu$ on an infinite dimensional real separable
Hilbert space $\mathcal H$.
By Lemma \ref{lem:cm-energy-invariance}, the analysis of
the Cameron--Martin energy can be reduced to
the case of a centred diagonal Gaussian measure
on $\ell^2(\mathbb N)$ of the form
$
\bigotimes_{n\geq1} N(0,\sigma_n^2),
$
where  \((\sigma_n)_{n\ge1}\) is a sequence of positive
numbers satisfying
\(
\sum_{n=1}^{\infty}\sigma_n^2<\infty
\). We continue to use the notation $\mu$ for this measure and focus on it throughout the remainder of this section.

\subsection{Explicit formula for the Cameron--Martin energy}\label{sec:energy-min}
In this subsection, we study the Cameron--Martin energy
\(J_\mu(\omega,r)\) for every fixed point $\omega\in \ell^2(\N)$. This is a simple variational problem of a general quadratic function.

%To make the solution explicit, 
For any fixed  $\omega \in \ell^2(\N)$,  we introduce the  \emph{profile functions} 
\begin{equation}
	\label{eq:random-Phi-Psi-def}
	\Phi_\omega(\lambda):=
	\sum_{n=1}^\infty \frac{\omega_n^2}{(1+\lambda \sigma_n^2)^2},
	\qquad
	\Psi_\omega(\lambda):=
	\sum_{n=1}^\infty
	\frac{\lambda^2\sigma_n^2}{(1+\lambda \sigma_n^2)^2}\,\omega_n^2,
	\qquad \forall \lambda\geq 0.
\end{equation}
Observe that $\Phi_\omega $ is continuous and non-increasing, and is decreasing whenever $\omega\neq 0$, with
$$
\Phi_\omega(0) =\sum_{n=1}^\infty \omega^2_n=\|\omega\|_{\ell^2(\N)}^2, \qquad  \lim_{\lambda\to +\infty}\Phi_\omega(\lambda)=0.
$$
Similarly, $\Psi_\omega $ is continuous and non-decreasing, and is increasing whenever $\omega\neq 0$, with
$$\Psi_\omega(0)=0, \qquad \lim_{\lambda\to +\infty}\Psi_\omega(\lambda) = \sum_{n=1}^\infty \frac{\omega_n^2}{\sigma_n^2}=\|\omega\|_{H_\mu}^2.
$$ 

Using these two profile functions, we give the following explicit expression for the Cameron--Martin energy $J_\mu( \omega, r) $ of the measure $\mu$.
\begin{proposition}\label{prop:exact-parametrization}
	Let  $\mu =\bigotimes_{n\ge1}N(0, \sigma_n^2)$ be a non-zero Gaussian measure on $ \ell^2 (\N)$. Fix $ \omega \in \ell^2(\N)$. 
	Then, for every $ r \ge  \| \omega \|_{ \ell^2 (\N)} $,  the energy $ J_\mu(\omega,r)$ is zero,  and for every $  0< r < \| \omega \|_{ \ell^2 (\N)} $, there exists a unique minimizer $ u^{(r)}  \in H_\mu $   verifying 
	\begin{equation}\label{eq:min-energy}
		J_\mu( \omega, r)  = \| u^{(r)} \|_{H_\mu}^2 \qand \| u^{(r)} - \omega \|_{ \ell^2 (\N)} = r .
	\end{equation}
	Moreover, with  $ \lambda > 0 $ being the unique solution of 
	$
	\Phi_\omega ( \lambda ) = r^2 $,  
	the minimizer is given by 
	\begin{equation*}
		%\sout{\| u^{(r)} \|_{H_\mu}^2 = \Psi_\omega (\lambda) = J_\mu ( \omega,r)  \qand }
		u_n^{(r)}  = \frac{\lambda  \sigma_n^2}{1 + \lambda  \sigma_n^2} \omega_n,  \quad \forall n \ge 1 
	\end{equation*}	
	and $J_\mu ( \omega,r)= \Psi_\omega (\lambda)$.
\end{proposition}

\begin{proof}
	Fix $\omega\in\ell^2(\N)$. If $r\ge \|\omega\|_{\ell^2(\N)}$, then $u=(u_n)_{n\geq 1}=0$ is admissible, so $J_\mu(\omega,r)=0$.
	Assume now that $0<r<\|\omega\|_{\ell^2(\N)}$. Taking \(H_\mu\) as the ambient Hilbert space equipped with inner product $\langle a, b\rangle_{H_\mu}=\sum_{n\geq1} \frac{a_nb_n}{\sigma_n^2}$  for $a=(a_n)_{n\geq1}$ and $b=(b_n)_{n\geq1}$ in $H_\mu$,  we  apply the Hilbert projection theorem  to prove the existence and uniqueness of the minimizer. Let \(i:H_\mu\hookrightarrow \ell^2(\mathbb N)\) denote the natural embedding. Since
	\(
	\|i(u)\|_{\ell^2(\mathbb N)}^2
	\leq
	\Bigl(\sup_{n\geq1}\sigma_n^2\Bigr)
	\|u\|_{H_\mu}^2,
	\)
	the embedding \(i\) is continuous. Define
	\[
	C_r(\omega)
	:=
	\left\{
	u\in H_\mu:
	\|i(u)-\omega\|_{\ell^2(\mathbb N)}\leq r
	\right\}.
	\]
	Since \(H_\mu\) is dense in \(\ell^2(\N)\), the set \(C_r(\omega)\) is
	nonempty. Moreover, it is a closed convex subset of \(H_\mu\).   Therefore,
	by the Hilbert projection theorem, there exists a unique  \(u^{(r)}\in C_r(\omega)\) such that
	\[
	J_\mu(\omega,r)
	=
	\|u^{(r)}\|_{H_\mu}^2
	=
	\min_{u\in C_r(\omega)}
	\|u\|_{H_\mu}^2.
	\]
	The minimizer cannot lie in the interior of $C_r(\omega)$ relative to \(H_\mu\). Indeed, otherwise one could scale it slightly toward the origin and strictly decrease the objective while staying admissible. Hence, 
	the constraint defining $C_r(\omega)$  is satisfied with equality at the minimizer, namely,
	\begin{equation}\label{eq:partial-min}
		J_\mu(\omega,r)
		=
		\min_{u\in \partial C_r(\omega)}
		\|u\|_{H_\mu}^2,
	\end{equation}
	where $\partial C_r(\omega)$ denotes the boundary  of $C_r(\omega)$.

	Consider the \emph{Lagrangian}
	\begin{equation*}
		L : ( u , \lambda ) \in H_\mu \times \R  \mapsto  \| u \|_{H_\mu}^2 + \lambda \left( \| \omega- u \|_{\ell^2 ( \N)}^2 - r^2 \right).
	\end{equation*}
	The function $L$ is differentiable, with partial derivatives given by
	\begin{equation*}
		%				\partial_\lambda L =  2  \left(  \|  u - \omega  \|_{\ell^2 ( \N)}^2 - r^2 \right) 				
		\partial_\lambda L = \|  u - \omega  \|_{\ell^2 ( \N)}^2 - r^2 					
	\end{equation*}
	and for $ v \in H_\mu$ by
	\begin{equation*}
		%				\partial_u L \cdot v =  2 \left( R_\mu (u,v) - \langle u- \omega , v \rangle_{\ell^2(\N)} \right) 
		\partial_u L \cdot v =  2 \left( \langle u,v\rangle_{H_\mu}+ \lambda \langle u- \omega , v \rangle_{\ell^2(\N)} \right)  
		.
	\end{equation*}
	Note that $  \partial_\lambda L  =  0 $ is equivalent to $ u \in \partial C_r (\omega) $   and on the boundary $ L( u ,\lambda) \equiv  \|u\|_{H_\mu}^2$.
	It follows from \eqref{eq:partial-min} that
	\begin{equation*}
		J_\mu ( \omega,r) := \inf_{ u \in \partial C_r (\omega) }  \|u\|_{H_\mu}^2 = L ( u^{(r)} , \lambda (r) )= \|u^{(r)}\|_{H_\mu}^2,
	\end{equation*}
	where  $ ( u^{(r)} , \lambda (r) )  $ is the unique critical point of $ L$ with $ \lambda (r)>0$. This proves \eqref{eq:min-energy}. Notice that the pair $ ( u^{(r)} , \lambda (r) )  $ satisfies
	\begin{equation*}
		%				\| u^{(r)} - \omega \|_{ \ell^2 (\N)} = r  \qand R_\mu (u, \cdot ) - \langle u- \omega , \cdot  \rangle_{\ell^2(\N)}  \equiv 0 
		\langle u^{(r)},\cdot\rangle_{H_\mu}+ \lambda(r) \langle u^{(r)}- \omega , \cdot \rangle_{\ell^2(\N)} \equiv 0 .
	\end{equation*}
	Evaluating this identity coordinatewise gives
	\begin{equation*}
		u^{(r)}_n = \frac{\lambda(r) \sigma_n^2}{1+\lambda(r)  \sigma_n^2} \, \omega_n
	\end{equation*}
	and   $  \lambda(r) $ verifies
	\[  \Phi_\omega ( \lambda(r)) =\sum \frac{\omega_n^2}{(1 +\lambda(r)  \sigma_n^2 )^2 } = r^2 . \]
	Since \( \sqrt{\Phi_\omega} \colon (0,\infty)\to(0,\|\omega\|_{\ell^2(\N)})\) is a decreasing
	diffeomorphism, $\lambda(r)$ is  the unique positive solution of  $ \Phi_\omega ( \lambda) = r^2 $. 
	This completes the proof. 
\end{proof}

Fix $\omega\in \ell^2(\N)$. For  $0<r<\|\omega\|_{\ell^2(\N)}$, let $\lambda_\omega(r)$ denote the unique number satisfying $\Phi_\omega(\lambda_\omega(r))=r^2$. We extend this definition to all \(r>0\) by setting 
\[
\lambda_\omega(r):=0, \quad \text{whenever} \quad r\geq \|\omega\|_{\ell^2(\N)}.
\]  
Hence, Proposition \ref{prop:exact-parametrization} implies that for all $r>0$,
\[J_\mu(\omega, r)=\Psi_\omega(\lambda_\omega(r)), \qquad \forall \omega\in \ell^2(\N).\] 

\subsection{Asymptotics for Cameron--Martin energy at Gaussian random centres}
\label{sec:energy-probability}

Recall that the Gaussian measure $\mu =\bigotimes_{n\ge1}N(0, \sigma_n^2)$ on $\ell^2(\N)$ with
\(
0<\sum_{n=1}^{\infty}\sigma_n^2<\infty 
\) is the object of study.  
Let 
\[
\nu:=\bigotimes_{n\ge1} N(0, \tau_n^2) \qquad \text{with} \qquad 0<\sum_{n=1}^\infty \tau_n^2<\infty
\]
be another  Gaussian measure on $\ell^2(\N)$, serving as an auxiliary tool, which is  singular with respect to $\mu$.  
To derive the asymptotics of small ball probabilities $\mu(B(\omega,r))$ as $r\downarrow0$ for  random centres $\omega\in \ell^2(\N)$ with law $\nu$,
we shall estimate the asymptotic behaviour of the Cameron--Martin energy $J_\mu(\omega, r)$ in this subsection.
%		as $r\downarrow0$ for $\nu$-almost all $\omega$. 

Given $\omega=(\omega_n)_{n\geq1}\in\ell^2(\mathbb N)$  distributed according to $\nu$, we can write $\omega_n=\tau_n \xi_n$ for every $n\geq1$, where $(\xi_n)_{n\geq1}$ is a sequence of i.i.d. $N(0,1)$ random variables. Recall the profile functions $\Phi_\omega$ and $\Psi_\omega$ defined in \eqref{eq:random-Phi-Psi-def} give an explicit expression for  $J_\mu(\omega, r)$ 	for every $\omega\in\ell^2(\N)$, as shown in Proposition \ref{prop:exact-parametrization}. 
In order to characterize the asymptotics of $J_\mu(\omega, r)$ for $\nu$-typical $\omega$, for $\lambda>0$, we  introduce the  following \textit{mean profiles}  $\overline\Phi$ and $\overline\Psi$:
\smallskip
\begin{equation}\label{eq:mean-profiles}
	\overline\Phi(\lambda)
	:= 	\mathbb{E}_{\omega\sim\nu} [\Phi_\omega(\lambda)]=
	\sum_{n=1}^\infty \frac{\tau_n^2}{(1+\lambda\sigma_n^2)^2},
	\qquad
	\overline\Psi(\lambda)
	:=	\mathbb{E}_{\omega\sim\nu} [\Psi_\omega(\lambda)]=
	\sum_{n=1}^\infty
	\frac{\lambda^2\sigma_n^2\tau_n^2}{(1+\lambda\sigma_n^2)^2}.
\end{equation}

\smallskip
We also  introduce the  variances of the normalized profiles $\frac{\Phi_\omega}{\overline{\Phi}}$ and $\frac{\Psi_\omega}{\overline{\Psi}}$: 
\smallskip
\begin{equation}
	\label{eq:def-QPhi-1}
	Q_{\Phi}(\lambda):=\mathbb E_{\omega\sim\nu}\Bigl[\Bigl(\frac{\Phi_\omega(\lambda)}{\overline{\Phi}(\lambda)}-1\Bigr)^2\Bigr]= 2\Bigl(\overline\Phi(\lambda)\Bigr)^{-2} \sum_{n=1}^\infty \dfrac{\tau_n^4}{(1+\lambda\sigma_n^2)^4},
	%	\qquad 
	%	Q_{\Psi}(\lambda):=\mathbb E_{\omega\sim\nu}\Bigl[\Bigl(\frac{\Psi_\omega(\lambda)}{\overline{\Psi}(\lambda)}-1\Bigr)^2\Bigr].
\end{equation}
and
\begin{equation}\label{eq:def-QPhi-2}
	%	Q_{\Phi}(\lambda)= 2\Bigl(\overline\Phi(\lambda)\Bigr)^{-2} \sum_{n=1}^\infty \dfrac{\tau_n^4}{(1+\lambda\sigma_n^2)^4},
	%	\qquad
	Q_{\Psi}(\lambda):=\mathbb E_{\omega\sim\nu}\Bigl[\Bigl(\frac{\Psi_\omega(\lambda)}{\overline{\Psi}(\lambda)}-1\Bigr)^2\Bigr]=2\Bigl(\overline\Psi(\lambda)\Bigr)^{-2} \sum_{n=1}^\infty \dfrac{\lambda^4\sigma_n^4\tau_n^4}{(1+\lambda\sigma_n^2)^4},
\end{equation}
where \(\mathbb{E}_{\omega\sim\nu}\) denotes the expectation with respect to \(\nu\).

Recall that a positive  function $L$ defined on $[0, +\infty)$ is said to be \textit{regularly varying} at $+\infty$ with index $\rho \in \mathbb{R}$ if, for every fixed $c>0$,
$$
\lim_{t \to +\infty}\frac{L(c t)}{L(t)} = c^\rho. 
$$
The constant $\rho$ is called the index of regular variation of $L$. We note that  the index of regular variation \(\rho_\Psi\) of the mean profile \(\overline{\Psi}\), 
if it exists, must be nonnegative, since \(\overline{\Psi}\) is non-decreasing.

Under  suitable regular variation conditions on mean profiles $\overline{\Phi}$ and $\overline{\Psi}$, and the vanishing of the variances $Q_{\Phi}$ and $Q_{\Psi}$ of the normalized profiles $\frac{\Phi_\omega}{\overline{\Phi}}$ and $\frac{\Psi_\omega}{\overline{\Psi}}$, we shall characterize the asymptotics of the Cameron--Martin energy $J_{\mu}(\omega, r)$ at random centres with law $\nu$ in terms of the mean profile $\overline{\Psi}$, as shown in  Theorem~\ref{thm:self-averaging} below.   
To state the theorem, we define $\overline{\lambda}(r)$ for all sufficiently small $r>0$ implicitly by
\begin{equation*}
	\label{eq:def-lambda-bar}
	\overline{\Phi}(\overline{\lambda}(r))=r^2.
\end{equation*}
Then $\overline{\lambda}(r)\to \infty$ as $r\downarrow0$.

\begin{theorem}
	\label{thm:self-averaging}
	%	\sout{Let $\nu=\bigotimes_{n\ge1}N(0,\tau_n^2)$. }
	Assume that
	\(
	\sum_{n=1}^\infty \frac{\tau_n^2}{\sigma_n^2}=\infty.
	\)
	Suppose 
	\(
	Q_{\Phi}(\lambda)\to0\),  \(
	Q_{\Psi}(\lambda)\to0 \)
	as \(\lambda\to\infty.\)
	Suppose further that $\overline{\Phi}$ and $\overline{\Psi}$ are regularly varying at $+\infty$ with indices $\rho_{\Phi}<0$ and  $\rho_{\Psi}\geq0$, respectively. Then,
	\begin{equation} \label{eq:prob}
		\frac{\lambda_\omega(r)}{\overline{\lambda}(r)}\to1
		\quad \text{and} \quad
		\frac{J_\mu(\omega, r)}{\overline{\Psi}(\overline{\lambda}(r))}\to1 \ \,
		\text{in \ probability \  as} \, r\downarrow0.
	\end{equation}
\end{theorem}

\begin{proof}
	The divergence of $	\sum_{n=1}^\infty \frac{\tau_n^2}{\sigma_n^2}$ ensures that $\tau_n\neq0$ for at least one $n$. This implies that
	$\nu$ is  atomless, and thus
	$ 	 	
	\nu(B(0,r))\to0$ as $r\downarrow0$
	by the continuity of measures from above.  Hence, the desired convergences in \eqref{eq:prob} follow from the assumptions  on $Q_{\Phi}$ and $Q_{\Psi}$, together with the  following estimates. For any $0<\varepsilon<1$, there exist $0<\eta<1$  and $0<\delta<1<\Delta<\infty$ such that  for all sufficiently small \(r>0\), 
	\begin{equation}
		\label{eq:lambda-random-vs-bar}
		\nu\Bigl(
		\Big|\frac{\lambda_\omega(r)}{\overline{\lambda}(r)}-1\Big|\geq 2\varepsilon\Bigr) \leq   \frac{\delta^2}{(1-\delta)^2} Q_\Phi((1+ \varepsilon)\overline\lambda(r)) +   \frac{\Delta^2}{(1-\Delta)^2}  Q_\Phi((1-\varepsilon)\overline\lambda(r)) +\nu(B(0,r))
	\end{equation}
	and
	\begin{equation}	\label{eq:Jr-random-vs-bar}
		\begin{aligned}
			\nu\left( \Big|
			\frac{J_{\mu}(\omega, r)}{\overline{\Psi}(\overline{\lambda}(r))}-1
			\Big|\geq 2\varepsilon\right)
			\leq & \frac{\delta^2}{(1-\delta)^2} Q_\Phi((1+ \eta)\overline\lambda(r)) +   \frac{\Delta^2}{(1-\Delta)^2}  Q_\Phi((1-\eta)\overline\lambda(r))
			\\
			&+
			\frac{4}{\varepsilon^2}
			Q_{\Psi}((1-\eta)\overline{\lambda}(r)) 
			+
			\frac{4}{\varepsilon^2}
			Q_{\Psi}((1+\eta)\overline{\lambda}(r)) + \nu(B(0,r)) .
		\end{aligned}
	\end{equation}
	We prove these two estimates in turn.
	Fix \(\varepsilon\in(0,1)\) and let \(r>0\) be sufficiently small.
	Set 
	$$A_\varepsilon:=
	\left\{ \omega\in\ell^2(\N): \left| \frac{\lambda_\omega(r)}{\overline{\lambda}(r)}-\1_{  \omega \in B(0,r)^c} \right|  \geq \varepsilon
	\right\},
	$$
	where \(B(0,r)^c\) denotes the complement of \(B(0,r)\)  in $\ell^2 (\N) $.
	By writing $$\frac{\lambda_\omega(r)}{\overline{\lambda}(r)}-1= \left(  \frac{\lambda_\omega(r)}{\overline{\lambda}(r)}-\1_{  \omega \in B(0,r)^c} \right) +\left( \1_{  \omega \in B(0,r)^c}   -1\right),$$ and using the fact that $\big|\1_{  \omega \in B(0,r)^c} -1\big|\geq\varepsilon$  if and only if $\omega\in B(0,r)$, we deduce that  the event on the left-hand side of
	\eqref{eq:lambda-random-vs-bar} satisfies
	\begin{equation}\label{eq:contain}
		\left\{\omega\in\ell^2(\N) :	\Big|\frac{\lambda_\omega(r)}{\overline{\lambda}(r)}-1\Big|\geq 2\varepsilon \right\}\subset A_{\varepsilon}\cup B(0,r).
	\end{equation}
	Thus, to prove \eqref{eq:lambda-random-vs-bar}, it suffices to  estimate the probability  \(\nu(A_\varepsilon)\).  By the definition of $\lambda_\omega$, we know that 
	\(\lambda_\omega(r)=0\) for  \(\omega\in B(0,r)\). Hence, $A_\varepsilon\subset B(0,r)^c$, and we may restrict our attention to $B(0,r)^c$.

	Note that for all sufficiently small $r>0$ and every $\omega\in B(0,r)^c$,  the quantity $\lambda_\omega(r)$ is the unique real solution of $\Phi_\omega(\lambda_\omega(r))=r^2$.  	Moreover, \(\Phi_\omega\) is strictly decreasing and continuous. Therefore, we obtain the following identity of events:
	\begin{equation} \label{eq:equal}
		A_\varepsilon^c \cap B(0,r)^c 
		= %\underbrace{ \left\{\omega \in \ell^2(\N) : \Phi_\omega((1+\varepsilon)\overline\lambda(r))<r^2 <\Phi_\omega((1-\varepsilon)\overline\lambda(r)) \right\} }_
		E_\varepsilon \cap B(0,r)^c,
	\end{equation}
	where
	$$
	E_\varepsilon =  \left\{\omega \in \ell^2(\N) : \Phi_\omega((1+\varepsilon)\overline\lambda(r))<r^2
	<
	\Phi_\omega((1-\varepsilon)\overline\lambda(r))
	\right\}.
	$$
	We now estimate the probability $\nu(E_\varepsilon)$ to obtain a bound for $\nu(A_\varepsilon)$.
	Since \(\overline\Phi\) is
	regularly varying at infinity with negative index \(\rho_{\Phi}<0\) and \(\overline{\lambda}(r)\to\infty\) as
	\(r\downarrow0\), we have
	\[
	\frac{\overline\Phi((1+\varepsilon)\overline\lambda(r))}
	{\overline\Phi(\overline\lambda(r))}
	\to (1+\varepsilon)^{\rho_{\Phi}}<1 \qand 
	\frac{\overline\Phi((1-\varepsilon)\overline\lambda(r))}
	{\overline\Phi(\overline\lambda(r))}
	\to (1-\varepsilon)^{\rho_{\Phi}}>1\quad \text{as } r\downarrow0.
	\]
	So, there exist constants   $0<\delta<1<\Delta <\infty$ such that for sufficiently small $r$, we have
	\begin{equation}\label{eq:L2}
		\frac{\overline\Phi((1+\varepsilon)\overline\lambda(r))}
		{\overline\Phi(\overline\lambda(r))}
		<\delta \qand 
		\frac{\overline\Phi((1-\varepsilon)\overline\lambda(r))}
		{\overline\Phi(\overline\lambda(r))}
		>\Delta.
	\end{equation}
	In order to compare $\Phi_\omega$ with $\overline\Phi$ for all $\omega\in \ell^2(\N)$, write
	\begin{eqnarray*}
		\Phi_\omega((1+\varepsilon)\overline\lambda(r)) 
		= \frac{\Phi_\omega((1+\varepsilon)\overline\lambda(r))}{\overline\Phi((1+\varepsilon)\overline\lambda(r))} \cdot 
		\frac{\overline\Phi((1+\varepsilon)\overline\lambda(r))}{\overline\Phi(\overline\lambda(r))} 
		\cdot \overline\Phi(\overline\lambda(r)).
	\end{eqnarray*}
	Then, by the first inequality in \eqref{eq:L2} and the definition of $\overline{\lambda}(r)$, it follows that
	\begin{eqnarray*}
		\Phi_\omega((1+\varepsilon)\overline\lambda(r)) 
		\leq  \frac{\Phi_\omega((1+\varepsilon)\overline\lambda(r))}{\overline\Phi((1+\varepsilon)\overline\lambda(r))}\cdot \delta \cdot r^2.
	\end{eqnarray*}
	Consequently, the Markov inequality provides
	\begin{eqnarray*}
		\nu\left( \Phi_\omega((1+\varepsilon)\overline\lambda(r))  \ge r^2 \right)
		\le \nu \left(   \frac{\Phi_\omega((1+\varepsilon)\overline\lambda(r))}{\overline\Phi((1+\varepsilon)\overline\lambda(r))}  \ge 1/\delta\right)\le  \frac{\delta^2}{(1-\delta)^2} \mathbb{E} _{\omega\sim\nu}\left(   \frac{\Phi_\omega((1+\varepsilon)\overline\lambda(r))}{\overline\Phi((1+\varepsilon)\overline\lambda(r))} -1\right)^2.
	\end{eqnarray*}
	Similarly, for all $\omega\in \ell^2(\N)$,  write
	\begin{eqnarray*}
		\Phi_\omega((1-\varepsilon)\overline\lambda(r)) 
		=  \frac{\Phi_\omega((1-\varepsilon)\overline\lambda(r))}{\overline\Phi((1-\varepsilon)\overline\lambda(r))} \cdot 
		\frac{\overline\Phi((1-\varepsilon)\overline\lambda(r))}{\overline\Phi(\overline\lambda(r))} 
		\cdot \overline\Phi(\overline\lambda(r)) .
	\end{eqnarray*}
	Then, by the second inequality in \eqref{eq:L2}, for sufficiently small $r$, we get 
	\begin{eqnarray*}
		\Phi_\omega((1-\varepsilon)\overline\lambda(r)) 
		\geq \frac{\Phi_\omega((1-\varepsilon)\overline\lambda(r))}{\overline\Phi((1-\varepsilon)\overline\lambda(r))}\cdot \Delta \cdot r^2.
	\end{eqnarray*}
	Since $\Delta>1$, we have $1/\Delta-1<0$, and thus by the Markov inequality
	\begin{eqnarray*}
		\nu\left( \Phi_\omega((1-\varepsilon)\overline\lambda(r))  \le r^2 \right)
		\le \nu \left(   \frac{\Phi_\omega((1-\varepsilon)\overline\lambda(r))}{\overline\Phi((1-\varepsilon)\overline\lambda(r))}  \le 1/\Delta\right)
		\le  \frac{\Delta^2}{(1-\Delta)^2} \mathbb{E}_{\omega\sim\nu} \left(   \frac{\Phi_\omega((1-\varepsilon)\overline\lambda(r))}{\overline\Phi((1-\varepsilon)\overline\lambda(r))} -1\right)^2.
	\end{eqnarray*}
	Therefore, combining the above estimates with \eqref{eq:def-QPhi-1}, we have
	\begin{equation*}
		\nu(E_\varepsilon)\geq
		1-  \frac{\delta^2}{(1-\delta)^2}  Q_\Phi((1+ \varepsilon)\overline\lambda(r)) -  \frac{\Delta^2}{(1-\Delta)^2}  Q_\Phi((1-\varepsilon)\overline\lambda(r)).
	\end{equation*}
	By \eqref{eq:equal}, it follows that
	\begin{equation}\label{eq:middle} 
		\nu(A_\varepsilon)=\nu( B(0,r)^c)-\nu(A_\varepsilon^c \cap B(0,r)^c) = \nu( B(0,r)^c)-\nu(E_\varepsilon \cap B(0,r)^c) 
		\leq 1- \nu(E_\varepsilon).
	\end{equation}
	Together  with \eqref{eq:contain}, the above two inequalities yield
	\eqref{eq:lambda-random-vs-bar}.

	We next prove \eqref{eq:Jr-random-vs-bar}. Write 
	\[
	\frac{J_\mu(\omega, r)}{\overline{\Psi}(\overline{\lambda}(r))}-1=\left( 	\frac{J_\mu(\omega, r)}{\overline{\Psi}(\overline{\lambda}(r))}-\1_{ \omega \in B(0,r)^c}\right)+ \left( \1_{ \omega \in B(0,r)^c}-1\right).
	\]
	Similarly as for \eqref{eq:contain}, the triangle inequality  provides
	\begin{equation}\label{eq:cc}
		\left\{\Big|
		\frac{J_\mu(\omega, r)}{\overline{\Psi}(\overline{\lambda}(r))}-1
		\Big|\geq 2\varepsilon \right\} \subset \left\{\Big|\frac{J_\mu(\omega, r)}{\overline{\Psi}(\overline{\lambda}(r))}-\1_{ \omega \in B(0,r)^c} \Big|\geq \varepsilon \right\} \cup B(0,r).
	\end{equation}
	Notice that \eqref{eq:L2} also holds for sufficiently small $r>0$, with \(\varepsilon\) replaced by any
	prescribed \(\eta\in(0,1)\), after enlarging \(\delta\) and decreasing
	\(\Delta\), if necessary. Using \eqref{eq:cc} and applying
	\eqref{eq:middle} with an \(\eta\in(0,1)\) to be chosen below, to prove \eqref{eq:Jr-random-vs-bar}, we need only to prove
	\begin{equation}\label{eq:measure}
		\nu	\left(  \Big|\frac{J_\mu(\omega, r)}{\overline{\Psi}(\overline{\lambda}(r))}-\1_{ \omega \in B(0,r)^c} \Big|\geq  \varepsilon  \right) \leq \nu(A_\eta) +
		\frac{4}{\varepsilon^2}
		Q_{\Psi}\bigl((1-\eta)\overline{\lambda}(r)\bigr)
		+
		\frac{4}{\varepsilon^2}
		Q_{\Psi}\bigl((1+\eta)\overline{\lambda}(r)\bigr).
	\end{equation}
	We again restrict our attention to \(B(0,r)^c\), since \(J_\mu(\omega,r)=0\) on \(B(0,r)\) by Proposition \ref{prop:exact-parametrization}.
	Let \(\rho_{\Psi}\ge0\) be the index of regular variation of \(\overline{\Psi}\)  at \(+\infty\).
	Now,  choose
	\(\eta\in(0,1)\) such that as $r\downarrow0$,
	\begin{equation}\label{eq:Psi-deterministic-ratios}
		\frac{\overline{\Psi}((1-\eta)\overline{\lambda}(r))}
		{\overline{\Psi}(\overline{\lambda}(r))}
		\to (1-\eta)^{\rho_{\Psi}}
		>
		\frac{1-\varepsilon}{1-\varepsilon/2},
		\qquad
		\frac{\overline{\Psi}((1+\eta)\overline{\lambda}(r))}
		{\overline{\Psi}(\overline{\lambda}(r))}
		\to(1+\eta)^{\rho_{\Psi}}
		<
		\frac{1+\varepsilon}{1+\varepsilon/2}.
	\end{equation} 
	For $r > 0$, we shall show that the event appearing on the left-hand side of \eqref{eq:measure} satisfies the following inclusion:
	\begin{equation} \label{eq:inclusion}
		\left\{  
		\Big|\frac{J_\mu(\omega, r)}{\overline{\Psi}(\overline{\lambda}(r))}-\1_{\omega \in B(0,r)^c} \Big|\geq \varepsilon
		\right\} \subset B(0,r)^c \cap( A_\eta\cup B_{-}^c \cup B_{+}^c).
	\end{equation}  		
	Here, the events  $B_{-}$ and $B_{+}$ are defined by 
	\begin{equation*}
		B_{-} :=
		\left\{ \omega \colon
		\Big|\frac{\Psi_\omega((1-\eta)\overline{\lambda}(r))}
		{\overline{\Psi}((1-\eta)\overline{\lambda}(r))}-1\Big|<\frac{\varepsilon}{2}
		\right\} \qand  B_{+}:=
		\left\{ \omega \colon
		\Big|\frac{\Psi_\omega((1+\eta)\overline{\lambda}(r))}
		{\overline{\Psi}((1+\eta)\overline{\lambda}(r))}-1\Big|<\frac{\varepsilon}{2}
		\right\}.
	\end{equation*}
	On the event $B(0,r)^c\cap A_{\eta}^c$, since \(\Psi_\omega\) is increasing and
	\(
	J_\mu(\omega,r)
	=
	\Psi_\omega(\lambda_\omega(r)),
	\) we have
	\[
	\Psi_\omega((1-\eta)\overline{\lambda}(r))
	\le
	J_\mu(\omega,r)
	\le
	\Psi_\omega((1+\eta)\overline{\lambda}(r)).
	\]
	Dividing the inequalities  by
	\(\overline{\Psi}(\overline{\lambda}(r))\), we obtain
	\begin{equation}\label{eq:divide}
		\frac{\Psi_\omega((1-\eta)\overline{\lambda}(r))}
		{\overline{\Psi}(\overline{\lambda}(r))}  
		\leq \frac{J_\mu(\omega,r)}
		{\overline{\Psi}(\overline{\lambda}(r))}
		\leq \frac{\Psi_\omega((1+\eta)\overline{\lambda}(r))}
		{\overline{\Psi}(\overline{\lambda}(r))}.
	\end{equation}
	On the event \(B(0,r)^c\cap A_{\eta}^c\cap B_{-}\cap B_{+}\), \eqref{eq:divide} and
	\eqref{eq:Psi-deterministic-ratios} yield
	\[
	\frac{J_\mu(\omega,r)}
	{\overline{\Psi}(\overline{\lambda}(r))}
	\geq \frac{\Psi_\omega((1-\eta)\overline{\lambda}(r))}
	{\overline{\Psi}((1-\eta)\overline{\lambda}(r))} \cdot \frac{\overline{\Psi}((1-\eta)\overline{\lambda}(r))}{\overline{\Psi}(\overline{\lambda}(r))}  >
	\left(1-\frac{\varepsilon}{2}\right)
	\frac{\overline{\Psi}((1-\eta)\overline{\lambda}(r))}
	{\overline{\Psi}(\overline{\lambda}(r))}
	>
	1-\varepsilon
	\]
	and 
	\[
	\frac{J_\mu(\omega,r)}
	{\overline{\Psi}(\overline{\lambda}(r))} \leq \frac{\Psi_\omega((1+\eta)\overline{\lambda}(r))}
	{\overline{\Psi}((1+\eta)\overline{\lambda}(r))} \cdot \frac{\overline{\Psi}((1+\eta)\overline{\lambda}(r))}{\overline{\Psi}(\overline{\lambda}(r))} 
	<
	\left(1+\frac{\varepsilon}{2}\right)
	\frac{\overline{\Psi}((1+\eta)\overline{\lambda}(r))}
	{\overline{\Psi}(\overline{\lambda}(r))}
	<
	1+\varepsilon.
	\]
	Hence,  
	\[
	\left\{\omega\in B(0,r)^c\colon  1-\varepsilon<\frac{J_\mu(\omega,r)}
	{\overline{\Psi}(\overline{\lambda}(r))}
	<
	1+\varepsilon
	\right\} \supset B(0,r)^c\cap A_{\eta}^c\cap B_{-} \cap B_{+}.
	\]
	Taking the complement with respect to $B(0,r)^c$,  we obtain  
	\eqref{eq:inclusion} as claimed.
	Consequently,
	\[
	\nu\left( \Big|
	\frac{J_\mu(\omega,r)}
	{\overline{\Psi}(\overline{\lambda}(r))} -
	\1_{\{\|\omega\|_{\ell^2(\N)}>r\}} \Big| \geq\varepsilon\right) \leq
	\nu( A_\eta)
	+\nu(B_{-}^{c})
	+\nu(B_{+}^{c}).
	\]
	By Chebyshev's inequality and \eqref{eq:def-QPhi-2},
	\[
	\nu(B_{-}^{c})
	\le
	\frac{4}{\varepsilon^2}
	Q_{\Psi}\bigl((1-\eta)\overline{\lambda}(r)\bigr) \quad \text{and} 
	\quad  \nu(B_{+}^{c})
	\le\frac{4}{\varepsilon^2} Q_{\Psi}\bigl((1+\eta)\overline{\lambda}(r)\bigr).
	\]
	Combining these estimates,  we obtain
	\eqref{eq:measure}, and hence \eqref{eq:Jr-random-vs-bar}.
\end{proof}
\begin{remark}
	In fact, we are only interested in $\nu$-typical points $\omega\in \ell^2(\N)$
	satisfying $$\lim_{r\downarrow 0} J_{\mu}(\omega,r)=+ \infty,$$ for which the Cameron--Martin energy  contributes nontrivially to
	the shifted small ball probabilities in Theorem~\ref{thm:shifted-small-ball}.
	The mean profile  \(\overline{\Psi}\) defined in \eqref{eq:mean-profiles},  which characterizes the asymptotics of $J_\mu(\omega,r)$, can be rewritten as  $\overline\Psi(\lambda)=
	\sum_{n=1}^\infty
	\left( \frac{\lambda\sigma_n^2}{1+\lambda\sigma_n^2}\right)^2 \frac{\tau_n^2}{\sigma_n^2}$ for $\lambda>0$. Then, 
	$\lim_{\lambda\to \infty} \overline{\Psi}(\lambda)=+\infty$ holds if and only if 
	\begin{equation}\label{eq:assumption}
		\sum_{n=1}^\infty \frac{\tau_n^2}{\sigma_n^2}=\infty.
	\end{equation}
	This explains the divergence assumption \eqref{eq:assumption} in Theorem \ref{thm:self-averaging}.
\end{remark}

%\section{Power-law regime}
\section{Local orders of random small ball probabilities in the power-law regime}
\label{sec:local-order-polynomial}

%In this section, we extend the result on local orders of Theorem~\ref{thm:almost-sure-local-order} from the case $\sigma_n=\tau_n=n^{-\alpha}$ with $\alpha>1/2$ to the more general exact power-law regime.
We now provide local orders of a measure $ \mu $ centred at points that are typical for an auxiliary measure $\nu = \bigotimes_{ n \ge 1} N( 0, \tau_n^2)  $  under the assumption \eqref{eq:assumption}. We actually restrict to the power-law regime in Theorem~\ref{thm:auxiliary-centre-asymptotics} below which, thanks to Lemma~\ref{lem:compare-mu}, will be enough to conclude the proof of Theorem~\ref{thm:main-polynomial-gen}. In the power-law regime, we set 
$$\sigma_n=\frac{1}{n^{\alpha}}  \qand \tau_n=\frac{1}{n^{\beta}}$$   with  $\alpha, \beta>\frac12$.
Observe that 
\(\frac{\tau_n^2}{\sigma_n^2}
= n^{-2(\beta-\alpha)}
\).  Consequently, assumption  \eqref{eq:assumption} is then equivalent to
\(
\beta\leq\alpha+\frac12.
\)
We therefore restrict our attention to the range
\[
\alpha>\frac12  \qand \frac12<\beta\leq\alpha+\frac12.
\]

%Let
Recall that 
\(
\mu_\alpha
:=
\bigotimes_{n\ge1}N(0,n^{-2\alpha})
\) denotes the Gaussian measure on $\ell^2(\N)$.  Under this specialization, the measures \(\mu\) and \(\nu\) introduced
above become  respectively \(\mu_\alpha\) and \(\mu_\beta\).

The goal of this section is to derive the local orders of the small ball probabilities $\mu_\alpha(B(\omega,r))$ at random centres $\omega\in \ell^2(\N)$ with law $\mu_\beta$ as $r\downarrow0$. Our main result  in the power-law regime is as follows.

\begin{theo}
	\label{thm:auxiliary-centre-asymptotics} 
	Let 
	%\(
	%\mu_\alpha
	%:=
	%\bigotimes_{n\ge1}N(0,n^{-2\alpha}),
	%\) where  
	\(\frac12<\beta<\alpha\).
	Then for \(\mu_\beta\)-a.e. \(\omega\in\ell^2(\N)\), 
	\begin{equation*}\label{eq:auxiliary}
		-\log\mu_\alpha(B(\omega,r))
		\asymp
		r^{-\frac{2(1+2(\alpha-\beta))}
			{2\beta-1}} \quad \text{as }
		r\downarrow0.
	\end{equation*}

\end{theo}

Note that the case $\beta=\alpha$ shown in \eqref{eq:local} follows from  Sytaja's formula \cite{Sytaja1974} and a theorem of  Dereich and Lifshits \cite{dereichproba05}. Although this case is not explicitly included in Theorem \ref{thm:auxiliary-centre-asymptotics} as our main focus in this section is on the case where $\mu_\alpha$ and $\mu_\beta$ are mutually singular, it can also be proved by the same argument here. To prove the above theorem, we use the shifted small ball inequalities in Theorem \ref{thm:shifted-small-ball}. Since the order  of  centred small ball probabilities has already been given in \eqref{eq:origin} in Theorem \ref{thm:almost-sure-local-order}, it remains to estimate the order of the Cameron--Martin energy $J_{\mu_\alpha}(\omega,r)$ as $r\downarrow0$ for $\mu_\beta$-almost every $\omega\in \ell^2(\N)$.

\subsection{Estimates for mean profiles}\label{sec:mean-profiles}

In this subsection, we shall first introduce  Sobolev spaces and describe the
Sobolev regularity of typical samples from measures $\mu_\alpha$ and $\mu_\beta$, in order to show that
\[
\lim_{r\downarrow0}J_{\mu_\alpha}(\omega,r)=+\infty
\qquad \text{for}\,\,
\mu_\beta\text{-a.e. }\omega\in\ell^2(\N).
\]
In Corollary~\ref{coro:estimates} below, we then give explicit
asymptotics for the functions
\(\overline{\Phi}\), \(\overline{\Psi}\), \(Q_\Phi\), and \(Q_\Psi\) defined in  \eqref{eq:mean-profiles}--\eqref{eq:def-QPhi-2}. These estimates are crucial for determining the order of Cameron--Martin energy in the next subsection.

For $s\ge 0$,
define the Sobolev space
$$
H^s := \left\{
u=(u_n)_{n\ge1}\in \ell^2(\N):
\sum_{n=1}^{\infty} n^{2s}|u_n|^2<\infty
\right\} \subset \ell^2(\N). 
$$
It is obvious that $H^s$ is decreasing as $s$ increases. For $t>0$, let 
$$
H^{t-} =\bigcap_{0 \leq s<t} H^s.
$$
Observe that the \emph{Sobolev exponent} of $ \mu_\alpha$ is given by 
$$
s^*_\alpha
: = \sup\left\{ s \ge 0: \sum_{n=1}^\infty n^{2s- 2\alpha} <\infty \right\}= \alpha - \frac{1}{2}.
$$
The measure $\mu_\alpha$ is concentrated on $H^{s^*_\alpha -}$, but $\mu_\alpha(H^s)=0$ for all $s>s^*_\alpha$. Moreover, $\mu_\alpha(H^{s^*_\alpha})=0$. See \cite{DashtiStuart2017} for more details. 

Note that  the  Cameron--Martin space of $\mu_\alpha$ coincides with the Sobolev space $H^\alpha$, that is,
\[
H^\alpha=H_{\mu_\alpha}:
=
\left\{
u=(u_n)_{n\ge1}\in \ell^2(\N):
\|u\|_{H_{\mu_\alpha}}^2
:=
\sum_{n=1}^\infty n^{2\alpha}|u_n|^2<\infty
\right\}.
\]
Recall that \(H_{\mu_\alpha}\)  is dense in \(\ell^2(\mathbb N)\) as the Cameron–Martin space. Nevertheless,
\(
\mu_\beta(H_{\mu_\alpha})=0,
\)
because
\(
s^*_\beta =\beta-\frac12 \leq \alpha.
\)
Moreover, as \(r\downarrow 0\), \(J_{\mu_\alpha}(\omega,r)\) converges to \(\|\omega\|_{H_{\mu_\alpha}}^2\), with the limit understood to be \(+\infty\) when \(\omega\notin H_{\mu_\alpha}\).
Hence, 
we obtain the following.
\begin{fact} \label{fact:infty}
	For \(\mu_\beta\)-almost every $\omega \in \ell^2(\N)$, 
	\[ \lim_{r\downarrow0} J_{\mu_\alpha}(\omega, r)=+\infty . \]
\end{fact}

Under this specialization, the  functions as defined in \eqref{eq:mean-profiles}--\eqref{eq:def-QPhi-2} become
\begin{equation}\label{eq:special}
	\overline\Phi(\lambda)
	=
	\sum_{n=1}^\infty \left( n^{\beta}(1+\lambda n^{-2\alpha})\right)^{-2},
	\qquad
	\overline\Psi(\lambda)
	=
	\lambda^2 \sum_{n=1}^\infty
	\left( n^{\alpha+\beta}(1+\lambda n^{-2\alpha})\right)^{-2},
\end{equation}
and 
\begin{equation} \label{eq:Q-second}
	Q_{\Phi}(\lambda)\!=\! 2\bigl(\overline\Phi(\lambda)\bigr)^{-2}\!
	\sum_{n=1}^\infty \! \left( n^{\beta}(1+\lambda n^{-2\alpha})\right)^{-4},
	\,\,\,
	Q_{\Psi}(\lambda)\!=\!
	2\bigl(\overline\Psi(\lambda)\bigr)^{-2}\! \lambda^4\!\sum_{n=1}^\infty \! \left( n^{\alpha+\beta}(1+\lambda n^{-2\alpha})\right)^{-4}.
\end{equation}

To study the asymptotics of
$\overline{\Phi}(\lambda)$, $\overline{\Psi}(\lambda)$,
$Q_\Phi(\lambda)$, and $Q_\Psi(\lambda)$
as $\lambda\to\infty$ in a unified way,
we introduce a family of auxiliary series
as a special case of the general framework
developed in Appendix \ref{app:asymptotic-estimates},
which concerns series with summands of the form
$K(\lambda f(n))$.
More precisely, for $a>1$ and $p,m>0$,
we take the power decay function
$f(x)=x^{-a}$ for $x\geq 1,$
and the differentiable function
$K(u)=u^p/(1+u)^m$ for $ u\geq0.$
The corresponding series is defined by
\begin{equation*}
	\mathcal{S}_{a,p,m}(\lambda)
	:=
	\sum_{n=1}^{\infty}K(\lambda f(n))
	=
	\sum_{n=1}^{\infty}
	\frac{(\lambda n^{- a })^p}
	{(1+\lambda n^{- a })^m},
	\qquad \forall \lambda>0.
\end{equation*}
We point out that  $\mathcal{S}_{a,p,m}(\lambda)<\infty$ for some (equivalently, every)
$\lambda>0$ if and only if $p>\frac1{ a }$.
Indeed, for every fixed $\lambda>0$, we have
$
K(\lambda n^{- a })
\sim\lambda^p n^{- a  p}
$ as $n\to\infty.
$ In what follows, we assume that $p>\frac1{ a }$.

%
%The series appearing in the definitions of
%$\overline{\Phi}$, $\overline{\Psi}$,
%$Q_{\Phi}$, and $Q_{\Psi}$ given in \eqref{eq:special}--\eqref{eq:Q-second}
%can all be expressed in terms of this family.
We now  present the following asymptotic estimates for the series $\mathcal{S}_{a,p,m}(\lambda)$ as $\lambda\to\infty$. The proof is provided  in Appendix \ref{app:asymptotic-estimates}.

%These functions will be used in the study of small ball asymptotics
%for Gaussian random centres.

\begin{proposition}\label{prop:asymp}
	Let $a>1$, $p>\frac1{ a }$ and $m>0$. 
	The following asymptotic estimates hold as
	$\lambda\to\infty$:
	\begin{equation*}
		\mathcal{S}_{a,p,m}(\lambda)
		=
		\begin{cases}
			C_{a,p,m}\lambda^{1/a }
			+O(1+\lambda^{p-m}),
			& \displaystyle \text{if }\quad  \frac{1}{ a }<p<m+\frac{1}{ a },
			\\[6pt]
			\displaystyle \frac{1}{ a }
			\lambda^{1/a }\log\lambda
			+O\bigl(\lambda^{1/a }\bigr),
			& \displaystyle \text{if }\quad  p=m+\frac{1}{ a },
			\\[6pt]
			\zeta\bigl( a (p-m)\bigr)\lambda^{p-m}
			\bigl(1+o(1)\bigr),
			& \displaystyle \text{if }\quad  p>m+\frac{1}{ a },
		\end{cases}
	\end{equation*}
	where the constant
	$
	C_{a,p,m}
	=
	\frac{
		\Gamma\bigl(p-\frac{1}{ a }\bigr)
		\Gamma\bigl(m+\frac{1}{ a }-p\bigr)
	}{
		a \,\Gamma(m)
	},
	$ and $\Gamma$ and $\zeta$ denote the Euler gamma function
	and the Riemann zeta function, respectively. 
	
\end{proposition}

To apply Proposition~\ref{prop:asymp} to the mean profiles $\overline{\Phi}$,  $\overline{\Psi}$
and normalized variances $Q_{\Phi}$, $Q_{\Psi}$ defined in
\eqref{eq:special}--\eqref{eq:Q-second},
we first express these quantities in terms of
\(\mathcal{S}_{a,p,m}\).  More precisely,
for $\alpha>\frac12$ and
$\frac12<\beta\le\alpha+\frac12$, we have
\[ 
\overline{\Phi}(\lambda)
=\lambda^{-\frac{\beta}{\alpha}}\,
\mathcal{S}_{2\alpha,\frac{\beta}{\alpha},2}(\lambda), \qquad
\overline{\Psi}(\lambda)
=\lambda^{1-\frac{\beta}{\alpha}}\,
\mathcal{S}_{2\alpha,1+\frac{\beta}{\alpha},2}(\lambda),
\]
and
\[
Q_\Phi(\lambda)
=2\lambda^{-\frac{2\beta}{\alpha}}\,\overline{\Phi}(\lambda)^{-2}\mathcal{S}_{2\alpha,\frac{2\beta}{\alpha},4}(\lambda), \qquad
Q_\Psi(\lambda)
=2\lambda^{2-\frac{2\beta}{\alpha}}\,\overline{\Psi}(\lambda)^{-2}\mathcal{S}_{2\alpha,2+\frac{2\beta}{\alpha},4}(\lambda).
\]
Thus, the asymptotics of these four quantities
follow directly from Proposition~\ref{prop:asymp}.

\begin{corollary} \label{coro:estimates}
	Assume that 
	\( \alpha>\frac12 \) and \(
	\frac12<\beta\leq \alpha+\frac12.
	\) 
	Then 
	%	 there exist positive constants $	C_{\Phi}$ and 	$C_{\Psi}$ only depending on $\alpha$ and $\beta$  such that  
	as $\lambda \to \infty$, the following asymptotic estimates hold:
	\begin{equation}
		\label{exps}
		\overline{\Phi}(\lambda) \sim 	C_{\Phi}\lambda^{-\frac{2\beta - 1}{2\alpha}}
		\qquad
		\text{and}
		\qquad
		\overline{\Psi}(\lambda) \sim \begin{cases}
			C_{\Psi}
			\lambda^{\frac{1+2(\alpha-\beta)}{2\alpha}},
			&
			\displaystyle \text{if} \quad \beta<\alpha+\frac12,
			\\[6pt]
			\displaystyle \frac{1}{2\alpha}\log\lambda,
			&
			\displaystyle  \text{if} \quad \beta=\alpha+\frac12, 
		\end{cases}
	\end{equation}
	and
	\begin{equation}\label{eq:QPhiQPsi}
		\begin{aligned}
			Q_\Phi(\lambda) \sim  C_{\Phi}^1 \lambda^{-\frac{1}{2\alpha}} \qquad \text{and} \qquad Q_\Psi(\lambda)\sim  
			\begin{cases}C_{\Psi}^1
				\lambda^{-\frac{1}{2\alpha}},
				&   \text{if} \quad \beta-\alpha<\dfrac14,
				\\[6pt]
				C_{\Psi}^2 \lambda^{-\frac{1}{2\alpha}} \log \lambda,
				& \text{if} \quad \beta-\alpha=\dfrac14,
				\\[6pt]
				C_{\Psi}^3\lambda^{-\frac{1-2(\beta-\alpha)}{\alpha}},
				& \text{if} \quad \dfrac14<\beta-\alpha<\dfrac12,
				\\[6pt]
				C_{\Psi}^4(\log \lambda)^{-2},
				& \text{if} \quad \beta-\alpha=\dfrac12,
			\end{cases}
		\end{aligned}
	\end{equation}
	where all the non-zero constants above depend only on $\alpha$ and $\beta$.
	
\end{corollary}

\subsection{Proof of local orders of random small ball probabilities}
\label{sec:local-order-random-polynomial}

Using Corollary~\ref{coro:estimates}, we now complete the proof of the main result of this section.

\begin{proof}[Proof of Theorem \ref{thm:auxiliary-centre-asymptotics}]
	We shall first show that $\Phi_\omega(\lambda)\sim \overline{\Phi}(\lambda)$ and $\Psi_\omega(\lambda)\sim \overline{\Psi}(\lambda)$ for \(\mu_\beta\)-a.e. $\omega$ as $\lambda\to\infty$.
	For any \(0<\gamma<1\),	we first prove these asymptotic estimates along the sequence $(\lambda_k)_{k\in\N}$ given by
	\begin{equation} \label{eq:range}
		\lambda_k=\exp(k^{\gamma}),
		\qquad \text{for } k\in \N,
	\end{equation}
	and then extend them to arbitrary sufficiently large $\lambda>0$.
	By \eqref{eq:QPhiQPsi}  in Corollary~\ref{coro:estimates}, we have
	\begin{equation*}\label{eq:upgrade}
		\sum_{k=1}^{\infty}
		Q_\Phi\bigl(\lambda_k\bigr)
		<\infty,
		\qquad \text{and} \qquad
		\sum_{k=1}^{\infty}
		Q_\Psi\bigl(\lambda_k\bigr)
		<\infty.
	\end{equation*}
	By \eqref{eq:def-QPhi-1}, \eqref{eq:def-QPhi-2} and Chebyshev's inequality, for every
	\(\varepsilon>0\), we have
	\[
	\sum_{k=1}^{\infty}
	\mu_\beta\left(
	\left|
	\frac{\Phi_\omega(\lambda_k)}
	{\overline{\Phi}(\lambda_k)}
	-1
	\right|
	>\varepsilon
	\right)
	<\infty,
	\qquad
	\text{and}
	\qquad
	\sum_{k=1}^{\infty}
	\mu_\beta\left(
	\left|
	\frac{\Psi_\omega(\lambda_k)}
	{\overline{\Psi}(\lambda_k)}
	-1
	\right|
	>\varepsilon
	\right)
	<\infty.
	\]
	Applying the Borel--Cantelli lemma for each $\varepsilon>0$, we obtain that for \(\mu_\beta\)-a.e. \(\omega\),
	\begin{equation}\label{key}
		\frac{\Phi_\omega(\lambda_k)}
		{\overline{\Phi}(\lambda_k)}
		\longrightarrow1,
		\qquad
		\frac{\Psi_\omega(\lambda_k)}
		{\overline{\Psi}(\lambda_k)}
		\longrightarrow1 \quad\text{as } \,\, k\to\infty.
	\end{equation}
	Now we pass from \(\lambda_k\) to an arbitrary \(\lambda\).
	Since \(\gamma<1\), we have
	\begin{equation}\label{eq}
		\frac{\lambda_{k+1}}{\lambda_k}=	\frac{\exp((k+1)^{\gamma})}{\exp(k^{\gamma})}
		=
		\exp\bigl((k+1)^{\gamma}-k^{\gamma}\bigr)
		\longrightarrow1\quad \text{as} \quad k\to\infty.
	\end{equation}
	For each \(\lambda\), choose
	\(k=k(\lambda)\in\mathbb N\) such that
	\(
	\lambda_k
	\le
	\lambda
	<
	\lambda_{k+1}.
	\)
	Then \(k(\lambda)\to\infty\) as \(\lambda\to\infty\).
	Since both \(\Phi_\omega\) and \(\overline{\Phi}\) are decreasing,
	\[\frac{
		\Phi_\omega(\lambda_{k+1})
	}{
		\overline{\Phi}(\lambda_k)
	}
	\le
	\frac{\Phi_\omega(\lambda)}{\overline{\Phi}(\lambda)}
	\le
	\frac{
		\Phi_\omega(\lambda_k)
	}{
		\overline{\Phi}(\lambda_{k+1})
	}.
	\]
	We show only that the lower bound converges to \(1\), since the
	upper bound is treated in the same way. Indeed, we write \[\frac{\Phi_\omega(\lambda_{k+1})}
	{\overline{\Phi}(\lambda_k)}
	=
	\frac{\Phi_\omega(\lambda_{k+1})}
	{\overline{\Phi}(\lambda_{k+1})}
	\cdot \frac{\overline{\Phi}(\lambda_{k+1})}
	{\overline{\Phi}(\lambda_k)}.\]  By \eqref{key}, the first factor on the right-hand side converges
	to \(1\) for \(\mu_\beta\)-almost every \(\omega\), while the second
	factor converges to \(1\) by \eqref{exps} and \eqref{eq}.  Hence, the squeeze theorem
	yields
	\begin{equation}\label{end1}
		\frac{\Phi_\omega(\lambda)}{\overline{\Phi}(\lambda)}
		\longrightarrow1 \quad\text{as } \lambda\to\infty
		\quad \text{for }
		\mu_\beta\text{-a.e.} \,\, \omega.
	\end{equation}
	Similarly, since both \(\Psi_\omega\) and \(\overline{\Psi}\) are increasing, we have
	\[
	\frac{
		\Psi_\omega(\lambda_k)
	}{
		\overline{\Psi}(\lambda_{k+1})
	}
	\le
	\frac{\Psi_\omega(\lambda)}{\overline{\Psi}(\lambda)}
	\le
	\frac{
		\Psi_\omega(\lambda_{k+1})
	}{
		\overline{\Psi}(\lambda_k)
	}.
	\]
	Together with \eqref{key}, \eqref{exps}, and \eqref{eq}, this yields
	\begin{equation}\label{end2}
		\frac{\Psi_\omega(\lambda)}{\overline{\Psi}(\lambda)}
		\longrightarrow1
		\quad\text{as }\lambda\to\infty \quad\text{for }
		\mu_\beta\text{-a.e.}\,\, \omega.
	\end{equation}

	Recall that $\overline{\lambda}(r)$ is defined as the unique positive solution of $\overline{\Phi}(\lambda)=r^2$. We shall now prove that $J_{\mu_\alpha}(\omega, r)\sim \overline{\Psi}(\overline{\lambda}(r))$ for  $\mu_\beta$-a.e. $\omega$ as $r\downarrow0$.

	Fix  $0\neq \omega \in \ell^2(\N)$.
	Recall that as in the proof of Theorem \ref{thm:self-averaging}, see equation \eqref{eq:equal}, for  sufficiently small \(r>0\), we have 
	\[
	1-\varepsilon<\frac{\lambda_\omega(r)}{\overline\lambda(r)}<
	1+\varepsilon \Longleftrightarrow
	\Phi_\omega((1+\varepsilon)\overline\lambda(r))<r^2
	<
	\Phi_\omega((1-\varepsilon)\overline\lambda(r)).
	\]
	Combining this with  the definition of $\overline{\lambda}(r)$ and  \eqref{end1}, we obtain
	\begin{equation}\label{rat}
		\frac{\lambda_\omega(r)}{\overline{\lambda}(r)}
		\longrightarrow1
		\quad \text{as }  r\downarrow0 \quad 
		\text{for }\mu_\beta\text{-a.e.} \,\, \omega.
	\end{equation}
	Using
	\(
	J_{\mu_\alpha}(\omega, r)
	=
	\Psi_\omega(\lambda_\omega(r)),
	\)
	we write
	\[
	\frac{J_{\mu_\alpha}(\omega, r)}{\overline{\Psi}(\overline{\lambda}(r))}
	=
	\frac{\Psi_\omega(\lambda_\omega(r))}
	{\overline{\Psi}(\lambda_\omega(r))}
	\cdot
	\frac{\overline{\Psi}(\lambda_\omega(r))}
	{\overline{\Psi}(\overline{\lambda}(r))}.
	\]
	As \( r\downarrow0\), the first factor converges to \(1\) by \eqref{end2}, while the second converges to \(1\)
	by \eqref{exps} and \eqref{rat}. Consequently,
	\begin{equation}\label{rat-end}
		\frac{J_{\mu_\alpha}(\omega, r)}{\overline{\Psi}(\overline{\lambda}(r))}
		\longrightarrow1
		\quad \text{as } r\downarrow0 \quad 
		\text{for }\mu_\beta \text{-a.e.} \,\, \omega.
	\end{equation}

	Finally, by comparing the asymptotic orders of the centred small ball probabilities and $J_{\mu_\alpha}(\omega,r)$, we shall give the asymptotic order of $\mu_\alpha( B(\omega,r))$ for $\mu_\beta$-a.e. $\omega$ as $r\downarrow0$.  	Since
	\(
	\overline{\Phi}(\overline{\lambda}(r))=r^2,
	\)
	the first asymptotic in \eqref{exps}  from  Corollary~\ref{coro:estimates} yields
	\(
	\overline{\lambda}(r)
	\asymp
	r^{-\frac{4\alpha}{2\beta-1}} .
	\)
	From the second asymptotic in \eqref{exps}, we then get
	\begin{equation*}
		\overline{\Psi}(\overline{\lambda}(r))\asymp
		r^{-\frac{2(1+2(\alpha-\beta))}{2\beta-1}}\quad \text{as} \,\, r\downarrow0.
	\end{equation*}
	Combining this with \eqref{rat-end}, we obtain, for
	\(\mu_\beta \)-almost every \(\omega\), 	as \( r\downarrow0,\)
	\begin{equation}\label{eq:order}
		J_{\mu_\alpha}(\omega, r)
		\asymp
		r^{-h}
		\qquad \text{with} \qquad h=\frac{2(1+2(\alpha-\beta))}
		{2\beta-1}.
	\end{equation}
	To estimate the randomly centred small ball probability, we use
	the shifted small ball inequalities in Theorem~\ref{thm:shifted-small-ball}, which give
	\begin{equation*}
		\label{eq:compare}
		-\log\mu_\alpha(B(0,r))
		+\frac12J_{\mu_\alpha}(\omega,r)
		\le
		-\log\mu_\alpha(B(\omega,r))
		\le
		-\log\mu_\alpha(B(0,r/2))
		+\frac12J_{\mu_\alpha}(\omega,r/2).
	\end{equation*}
	Thus it remains to compare the centred small ball term with the
	Cameron--Martin energy. Theorem~\ref{thm:small-ball-polynomial}
	gives
	\[
	-\log\mu_\alpha(B(0,r))
	\asymp
	r^{-\frac{2}{2\alpha-1}}
	\qquad \text{as }  r\downarrow0.
	\]
	Comparing this exponent with \(h\) in \eqref{eq:order}, we have  \(
	h-\frac{2}{2\alpha-1}
	=
	\frac{8\alpha(\alpha-\beta)}
	{(2\beta-1)(2\alpha-1)} > 
	0
	\) since  \(\frac12<\beta < \alpha\). 
	Hence, 
	\[
	-\log\mu_\alpha(B(\omega,r))
	\asymp
	r^{-h}
	\quad \text{as} \,\, r\downarrow0, \quad
	\text{for }\mu_\beta\text{-a.e.} \,\, \omega.
	\]
\end{proof}

\begin{remark}
	In fact, for $\mu_\beta$-almost every $\omega$, the limits  of the normalized profiles $\frac{\Phi_\omega}{\overline{\Phi}}$ and $\frac{\Psi_\omega}{\overline{\Psi}}$ in 
	\eqref{end1} and \eqref{end2} remain valid for $\alpha>\frac12$ and $\frac12<\beta  \leq  \alpha +\frac12$, rather than only for \(\frac12<\beta < \alpha\). Indeed, by the variance estimates for the normalized profiles given in
	\eqref{eq:QPhiQPsi}, it suffices to restrict the parameter
	\(\gamma\) in \eqref{eq:range} from \(0<\gamma<1\) to
	\(\frac12<\gamma<1\).
\end{remark}

\section{From the power-law regime to general Gaussian measures on Hilbert spaces}
\label{sec:results}

With the preparations developed in the preceding sections, we are now ready to prove our main result---Theorem~\ref{thm:main-polynomial-gen}. We then apply it to Gaussian measures induced by fractional Brownian motions, including the standard Wiener measure as a special case.

\subsection{Proof of the main result}\label{sec:proof-main-theorem}
To prove the upper bound in
Theorem~\ref{thm:main-polynomial-gen}, we first need
an estimate for the metric entropy of
infinite dimensional Hilbert ellipsoids.
For \(s>0\) and \(R>0\), define
the  Hilbert ellipsoid
\begin{equation}\label{eq:E(s,R)}
	E(s,R)
	:=
	\left\{u=(u_n)_{n\geq 1}\in \ell^2(\mathbb N):
	\sum_{n=1}^{\infty} n^{2s}|u_n|^2\leq R^2
	\right\}.
\end{equation}
For a subset \(A\) of a metric space \((X,d)\) and \(\rho>0\), let
\(N_\rho(A)\) denote the smallest  number of closed balls of radius \(\rho\)
required to cover \(A\).
The following theorem gives the exact growth order
of the metric entropy of $E(s,R)$.

\begin{theorem}
	\label{thm:ellipsoid-entropy}
	Let \(s>0\). There exist constants \(c_s>0\) and \(C_s>0\)  such that, 
	for all $R>0$ and all  \(\rho\) satisfying $0<\rho\leq R/4^s$,  the covering number of the ellipsoid $E(s,R)$ verifies
	\[
	c_s\left(\frac{R}{\rho}\right)^{1/s}
	\leq
	\log N_\rho(E(s,R))
	\leq
	C_s\left(\frac{R}{\rho}\right)^{1/s}.
	\]
\end{theorem}

This two-sided estimate can be deduced as a direct application of \cite[formula (2.9)]{LuschgyPages04}, which in fact gives the exact asymptotic constant
of the metric entropy.

The growth exponent of the metric entropy, unlike its exact asymptotic constant, is invariant under bi-Lipschitz transformations.	For the study of the geometry of Gaussian measures, this exponent is therefore of particular interest, and it suffices to determine it.  For the sake of completeness, we provide a concise proof of Theorem \ref{thm:ellipsoid-entropy} in Appendix~\ref{sec:entropy}.

We begin by recalling some  notions that will be used in  the proof of Theorem~\ref{thm:main-polynomial-gen}. 	Let $\mathcal{H}$ be an infinite dimensional separable Hilbert space. Let $ \mu$ be a centred non-degenerate Gaussian measure on $\mathcal{H}$ with
well defined power decay $d(\mu)\in (1,\infty)$. By Lemma \ref{lem:spectral-power-decay}, we can write
$$ \alpha := \frac{d(\mu)}{2} = \lim_{ n \to \infty } \frac{-\log\lambda_n}{2\log n},$$
where $(\lambda_n)_{n\geq1}$ are the eigenvalues of the covariance operator $Q_\mu$ of $\mu$, arranged in non-increasing order and counted with multiplicity. Recall that for every $ \varepsilon \in ( 0 , \alpha-1/2) $, the bounded linear maps $\iota_\varepsilon$ and $\pi_\varepsilon$ defined in \eqref{eq:def-i0ta-pi} give the following  pushforward relations:
\begin{equation} \label{eq:pushforward}
	\mu = (\iota_\varepsilon)_\ast \mu_{\alpha-\varepsilon} \qand  \mu_{\alpha+\varepsilon} = (\pi_\varepsilon)_\ast \mu,
\end{equation} 
where $\mu_\alpha=\bigotimes_{n\ge1}N(0, n^{-2\alpha})$. Moreover, their  restrictions to the corresponding Cameron--Martin spaces
\begin{equation*}
	\iota_\varepsilon \colon H_{\mu_{\alpha - \varepsilon}} \to H_\mu \qand \pi_\varepsilon \colon H_\mu  \to H_{ \mu_{\alpha + \varepsilon}}  
\end{equation*}
are isometries   as shown by the following identities:  
\begin{equation}\label{eq:iso}
	\|\iota_\varepsilon(\omega)\|_{H_\mu}^2
	=
	\sum_{n=1}^{\infty}
	\frac{
		\left|
		\omega_n\sqrt{\lambda_n}\,
		n^{\alpha-\varepsilon}
		\right|^2
	}{\lambda_n} 
	=
	\sum_{n=1}^{\infty}
	n^{2(\alpha-\varepsilon)}|\omega_n|^2 
	=
	\|\omega\|_{H_{\mu_{\alpha-\varepsilon}}}^2, \quad \text{for every } \omega\in H_{\mu_{\alpha - \varepsilon}},
\end{equation}
and 
\[
\|\pi_\varepsilon(x)\|_
{H_{\mu_{\alpha+\varepsilon}}}^2
=
\sum_{n=1}^{\infty}
n^{2(\alpha+\varepsilon)}
\left|
\frac{x_n}
{\sqrt{\lambda_n}\,
	n^{\alpha+\varepsilon}}	
\right|^2=
\sum_{n=1}^{\infty}
\frac{|x_n|^2}{\lambda_n} =
\|x\|_{H_\mu}^2, \quad \text{for every } x\in H_\mu.
\]
The pushforward relations in \eqref{eq:pushforward} play a key role in the proof of Theorem~\ref{thm:main-polynomial-gen}, which we now present.

\begin{proof}[Proof of Theorem~\ref{thm:main-polynomial-gen}]
	Up to translation, we may assume that $\mu$ is centred without changing its power decay or the orders of its level sets.
	
	By Anderson's inequality in Theorem~\ref{thm:anderson}, for every $ x  \in \mathcal{H}$ and $r>0$, we have 
	\[ 
	\mu \left( B (  x  , r) \right)  \le \mu \left( B(0,r) \right).
	\]
	Consequently, the equality \eqref{eq:origin} in Theorem \ref{thm:almost-sure-local-order} implies that for every $ x  \in \mathcal{H}$,
	\[ \underline{\ord}_\loc \mu ( x ) \ge \underline{\ord}_\loc \mu (0)  =\frac{2}{2\alpha  -1 }.   \]
	This yields $ E_\mu (h) = \emptyset$  for  $h < \frac{2}{2\alpha -1 } $.
	
	\medskip
	We now consider $ h    \geq  \frac{2}{2\alpha-1}$ and show that $ \ord_H E_\mu (h) = \ord_P   E_\mu (h) = \frac{h+2}{2\alpha }$. 
	By Theorem~\ref{thm:Hausdorff-packing-scales}, it is enough to prove $\ord_H E_\mu (h) \ge \frac{h+2}{2\alpha}$ and $\ord_P E_\mu (h) \le \frac{h+2}{2\alpha}$.
	We start by showing the bound 
	\begin{equation} \label{eq:H-bound}
		\ord_H E_\mu (h) \ge \frac{h+2}{2\alpha},\qquad \forall h    \geq  \frac{2}{2\alpha-1}. 
	\end{equation}
	Set $\beta := \frac{1}{2} + \frac{2\alpha}{h+2}$ and note that
	\[
	\frac{1}{2} < \beta \leq \alpha  \qand 
	h = \frac{2\left( 1+2(\alpha-\beta) \right) }
	{2\beta-1}.
	\]
	Let $(f_n)_{n\geq1}$ be an orthonormal eigenbasis of $Q_\mu$, with corresponding eigenvalues $(\lambda_n)_{n\geq1}$.
	We define an auxiliary centred Gaussian measure $\nu$ on $\mathcal H$ by specifying its covariance operator $Q_\nu$ as
	\[
	Q_\nu f_n = \lambda_n n^{2(\alpha-\beta)}f_n,
	\qquad \forall n\geq1.
	\]
	Since $  \lambda_n n^{2(\alpha-\beta)} = n^{-2\beta+o(1)} $  as $n\to\infty$
	and $\beta>1/2$, this covariance operator is of trace class and $\nu$ is well defined. For every $\varepsilon>0$ sufficiently small, we have the identities 
	\begin{equation}\label{eq:nu-pushforwards}
		\nu
		=
		(\iota_\varepsilon)_*\mu_{\beta-\varepsilon}
		\qand
		\mu_{\beta+\varepsilon}
		=
		(\pi_\varepsilon)_*\nu
	\end{equation}
	with the maps $\iota_\varepsilon$ and $\pi_\varepsilon$  defined in \eqref{eq:def-i0ta-pi}.
	By Theorem~\ref{thm:auxiliary-centre-asymptotics} when $\beta<\alpha$, and by  \eqref{eq:local}  (which was shown in the proof of Theorem~\ref{thm:almost-sure-local-order}) when $\beta=\alpha$, we obtain
	\[
	\ord_{\loc}\mu_{\alpha-\varepsilon}
	=
	\frac{2\left( 1+2(\alpha-\beta) \right) }
	{2(\beta-\varepsilon)-1}
	\qquad
	\mu_{\beta-\varepsilon}\text{-a.e.} \qand \ord_{\loc}\mu_{\alpha+\varepsilon}
	=
	\frac{2\left( 1+2(\alpha-\beta) \right) }
	{2(\beta+\varepsilon)-1}
	\qquad
	\mu_{\beta+\varepsilon}\text{-a.e.}
	\]
	Applying Lemma~\ref{lem:compare-mu} to $\mu$ and using the above estimates together with \eqref{eq:nu-pushforwards}, we obtain
	\[
	\overline{\ord}_{\loc}\mu
	\leq
	\frac{2\left( 1+2(\alpha-\beta) \right) }
	{2(\beta-\varepsilon)-1}
	\qquad
	\nu\text{-a.e.} \qand \underline{\ord}_{\loc}\mu
	\geq
	\frac{2 \left( 1+2(\alpha-\beta) \right) }
	{2(\beta+\varepsilon)-1}
	\qquad
	\nu\text{-a.e.}
	\]
	Letting $\varepsilon$ go to zero yields
	\[
	\ord_{\loc}\mu=h
	\qquad
	\nu\text{-a.e.},
	\]
	or equivalently, $ \nu\left( E_\mu(h) \right) =1$. 
	By the mass distribution principle of Theorem~\ref{thm:mass-distribution-exact-level}, we have
	\[
	\ord_H E_\mu(h)
	\geq
	\ord_H\nu
	\geq   \frac{2}{2\beta-1}=
	\frac{h+2}{2\alpha},
	\]
	where the second inequality follows by applying  Theorem~\ref{thm:almost-sure-local-order} to the measure $\nu$.
	This proves \eqref{eq:H-bound}.

	\smallskip 
	We now prove the  remaining bound
	\begin{equation}\label{eq:P-bound}
		\ord_P E_\mu(h)
		\leq
		\frac{h+2}{2\alpha}, \qquad \forall h  \geq  \frac{2}{2\alpha-1} .
	\end{equation}
	This  is obtained by comparing balls in the Cameron--Martin space of $\mu$ with those of $\mu_{\alpha-\varepsilon}$ and then applying Theorem~\ref{thm:ellipsoid-entropy}.
	Fix $t>h$ and $\varepsilon\in(0,\alpha -1/2)$.
	Set the radius  
	\[
	r_\ast
	:= 
	\left(\frac{\sqrt2}{4^{\alpha-\varepsilon}}
	\right)^{\frac{2}{t+2}},
	\]
	and choose an integer $m_0 \ge 1$ such that $    m_0^{-1} \le r_\ast $.  For every  $m \ge m_0$, consider the set
	\begin{equation} \label{eq:def-E-mu}
		E_{\mu,m}(t)
		:= \left\{  x \in \mathcal{H}: \frac{\log\log\frac{1}{\mu(B( x ,r))}}{-\log r} \le t
		\quad\text{for every } 0 < r < \frac{1}{m}  \right\}.
	\end{equation}
	The sets $E_{\mu,m}(t)$ are increasing with $m$, and the definition of the local order gives
	\begin{equation*}\label{eq:level-set-cover}
		E_\mu(h)
		\subset
		\bigcup_{m\geq m_0}E_{\mu,m}(t).
	\end{equation*}
	Consequently, by countable stability of packing order, see~\cite[Lemma 2.21]{helfter2025scales}, to prove \eqref{eq:P-bound}, it is enough to show that
	\begin{equation}\label{eq:target-Em}
		\ord_P E_{\mu,m} (t) \le \frac{t+2}{2 (\alpha- \varepsilon) }, \qquad \forall m \ge m_0
	\end{equation}
	and take $t$ close to $h$ and $\varepsilon$ close to $0$. 
	
	For $r>0$, define the Cameron--Martin balls
	\[
	K_{\mu,r}(t)
	:=
	\left\{
	u\in H_\mu:
	\|u\|_{H_\mu}^2\leq 2r^{-t}
	\right\}.
	\]
	Since, by \eqref{eq:iso}, $\iota_\varepsilon$ is an isometry between the Cameron--Martin spaces $H_{\mu_{\alpha-\varepsilon}}$ and $H_\mu$, it yields 
	\begin{equation}\label{eq:ellipsoid-identification}
		K_{\mu,r}(t)
		=
		\iota_\varepsilon
		\left( K_{\mu_{\alpha-\varepsilon},r}(t) \right) .
	\end{equation}
	By definition of $ E_{\mu,m} (t) $ in \eqref{eq:def-E-mu}, for $ r < m^{-1} $, note that 
	\begin{equation}\label{eq:mass-lower-general}
		\mu(B( x ,r))
		\geq
		\exp(-r^{-t}),\qquad \forall x\in  E_{\mu,m} (t).
	\end{equation}
	On the other hand, the upper shifted small ball inequality in Theorem~\ref{thm:shifted-small-ball} gives
	\[
	\mu(B( x ,r))
	\leq
	\mu(B(0,r))
	\exp\left(-\frac12J_\mu( x ,r)\right)
	\leq
	\exp\left(-\frac12J_\mu( x ,r)\right),
	\]
	where $ J_\mu$ is the Cameron--Martin energy for $ \mu$, i.e.
	\[
	J_\mu( x ,r)
	:=
	\inf\left\{
	\|u\|_{H_\mu}^2:
	u\in H_\mu,\ 
	\| x -u\|_{\mathcal{H}}\leq r
	\right\}.
	\]
	Combining this inequality with \eqref{eq:mass-lower-general}, we obtain $	J_\mu( x ,r)\leq 2r^{-t}.$
	Hence $ x $ lies within the $r$-neighbourhood in $\mathcal{H}$  of $K_{\mu,r}(t)$.
	In particular, it follows
	\begin{equation}\label{eq:cover-general-by-ellipsoid}
		N_{2r} \left( E_{\mu,m}(t) \right)
		\le 
		N_r  \left(  K_{\mu,r}(t) \right) .
	\end{equation}
	By \eqref{eq:ellipsoid-identification} and since $ \iota_\varepsilon $ is $ M_\varepsilon$-Lipschitz, one obtains 
	\begin{equation}\label{eq:cover-ellipsoid-comparison}
		N_r\left( K_{\mu,r}(t) \right) 
		\leq
		N_{r/M_\varepsilon}
		\left( K_{\mu_{\alpha-\varepsilon},r}(t) \right) .
	\end{equation}
	With the notation from \eqref{eq:E(s,R)}, one has
	\[
	K_{\mu_{\alpha-\varepsilon},r}(t)
	=
	E\left(
	\alpha-\varepsilon,
	\sqrt{2}\,r^{-t/2}
	\right).
	\]
	Theorem~\ref{thm:ellipsoid-entropy} with $s = \alpha-  \varepsilon$, $ R = \sqrt{2} r^{-t/2}$ and  $\rho = \frac{r}{M_\varepsilon}$ consequently provides  a constant $C_{\alpha-\varepsilon} >0 $ such that 
	\begin{equation}
		\label{eq:general-ellipsoid-covering}
		\log
		N_{r/M_\varepsilon}
		\left( K_{\mu_{\alpha-\varepsilon},r}(t) \right) 
		\le  
		%C_{\alpha-\varepsilon} \left( \frac{\sqrt2\,r^{-t/2}}{r/ M_\varepsilon} \right)^{1/(\alpha-\varepsilon)} =  
		C_{\alpha-\varepsilon}
		\left( \sqrt2M_\varepsilon \right) ^{1/(\alpha-\varepsilon)}
		r^{-\frac{t+2}{2(\alpha-\varepsilon)}}.
	\end{equation}
	It follows from \eqref{eq:cover-general-by-ellipsoid}--\eqref{eq:general-ellipsoid-covering} that
	\[
	\overline{\ord}_B E_{\mu,m}(t)
	\leq
	\frac{t+2}{2(\alpha-\varepsilon)},\qquad \forall m \geq m_0.
	\]
	Theorem~\ref{thm:Hausdorff-packing-scales} therefore gives
	\begin{equation*}\label{eq:packing-slice-bound}
		\ord_P E_{\mu,m}(t)
		\leq
		\frac{t+2}{2(\alpha-\varepsilon)},
		\qquad\text{for every }m\geq m_0.
	\end{equation*}
	This is exactly  \eqref{eq:target-Em}, which provides \eqref{eq:P-bound} and thus ends the proof. 
\end{proof}

\subsection{Applications to Wiener measures}\label{sec:application}

Gaussian measures induced by fractional Brownian motions form an important class of measures on the infinite dimensional Hilbert space \(L^2([0,1])\), with the standard Wiener measure as a special case. In this subsection, we apply Theorem~\ref{thm:main-polynomial-gen} to this class of measures to obtain  their multifractal spectra.

We begin by recalling the definition of fractional Brownian
motion and the Gaussian measure it induces; see \cite{Bogachev1998,dereich03,li1999approximation,Bronski2003,monrad1995small}
for further details. A fractional Brownian motion $B^H=(B_t^H)_{t\in[0,1]}$ with Hurst
parameter $H\in(0,1)$ is a continuous-time Gaussian process
with continuous sample paths on $[0,1]$, initial  value $B_0^H=0$, mean value  $\mathbb{E}[B_t^H]=0$ for every $t\in[0,1]$,  and covariance function 
\begin{equation*}\label{eq:fbm-covariance}
	R_H(s,t)
	:=\mathbb{E}[B_s^H B_t^H]
	=\frac{1}{2}
	\left(s^{2H}+t^{2H}-|t-s|^{2H}\right),
	\qquad \forall s,t\in[0,1].
\end{equation*}
We may therefore regard $B^H$ as a random element of $L^2([0,1])$. We denote by $W^H$ the induced centred Gaussian measure on $L^2([0,1])$.
Its covariance operator $Q_{W^H}$ is given by
\begin{equation*}\label{eq:fbm-covariance-operator}
	(Q_{W^H} f)(t)
	=
	\int_0^1 R_H(t,s)f(s)\,\mathrm{d}s, \qquad 
	\forall f\in L^2([0,1])
\end{equation*}
for almost every \(t\in[0,1]\).

When $H=\frac12$, the process $B^{1/2}$
is a standard Brownian motion. Consequently, \(W:=W^{1/2}\) is the  Wiener measure viewed as a Gaussian measure on $L^2([0,1])$.

\begin{proof}[Proof of  Corollary \ref{coro:wiener-measures}]

	By 	\cite[Theorem~1]{Bronski2003}, we know that the eigenvalues
	$(\lambda_n)_{n\ge1}$ 
	of the covariance operator $Q_{W^H}$, arranged in non-increasing order and counted with multiplicity, verify
	\[
	\lambda_n
	=
	\frac{\sin(\pi H)\Gamma(2H+1)}{\pi^{2H+1}}
	n^{-(2H+1)}(1+o(1))
	\qquad\text{as }n\to\infty,
	\]
	where $\Gamma$ denotes the  Euler gamma function. Since $\sin(\pi H)\Gamma(2H+1)>0$, it follows that
	\[
	\lim_{n\to\infty}
	\frac{-\log\lambda_n}{\log n}
	=
	2H+1.
	\]
	Lemma~\ref{lem:spectral-power-decay} therefore gives
	$
	d(W^H)
	=
	2H+1 \in (1,3)
	$.
	Applying Theorem~\ref{thm:main-polynomial-gen} completes the proof. 
\end{proof}

\makeatletter
\newcommand{\appendixheading}[1]{%
	\let\appendixheading@savedformat\@seccntformat
	\let\appendixheading@savedcontentsline\addcontentsline
	\renewcommand{\@seccntformat}[1]{}%
	\renewcommand{\addcontentsline}[3]{%
		\appendixheading@savedcontentsline{##1}{##2}{#1}%
	}%
	\section{#1}%
	\let\@seccntformat\appendixheading@savedformat
	\let\addcontentsline\appendixheading@savedcontentsline
}
\makeatother

\appendix
\appendixheading{Appendix A}
\label[appendix]{app:asymptotic-estimates}

In this appendix, we derive  asymptotics. We consider functions of the  form
\begin{equation}\label{eq:sum-funct}
	\mathcal S (t)=\sum_{n=1}^{\infty}K\bigl(tf(n)\bigr),
	\qquad \forall t>0,
\end{equation}
where $f:[1,\infty)\to(0,f(1)]$ is a continuous, strictly decreasing function such that 
\[
\lim_{x\to+\infty}f(x)=0,
\]
and  $K:( 0,\infty)\to\mathbb R$ is a differentiable function that extends continuously to $0$ by $K(0)=0$.

If $K$ takes positive values, the function $\mathcal{S}(t)$ is well defined for all $t>0$ and it takes positive values including $+\infty$. 
If $K$ takes signed values, conditions are needed to ensure the convergence of the series defining $\mathcal{S}$. We shall propose integral asymptotics of $\mathcal{S}(t)$ as $t\to +\infty$.

\subsection{Integral asymptotics}
We shall show that when $K$ is assumed to be a differentiable function, under the integrability of $K' f^{-1} $, we have an integral representation of  $\mathcal{S}(t)$ in terms of  $ f^{-1} $ and $K'$. 
%Notice that if $K$ is only assumed to be of locally bounded variation on $(0,+\infty)$, there is still a Lebesgue–Stieltjes integral representation of $\mathcal{S}$. But we don't discuss this further.

\begin{proposition}\label{prop:representation}
	
	With the notation and conditions from above, 
	fix $t>0$. Assume that
	\begin{equation}\label{eq:intergal}
		\int_0^{tf(1)} |K'(u)|\lfloor f^{-1} (u/t) \rfloor  \d  u<\infty.
	\end{equation}
	Then  the series $\mathcal{S}(t)=\sum_{n=1}^{\infty}K(tf(n))$ converges absolutely, and
	\begin{equation}\label{eq:represtation}
		\mathcal{S}(t)
		=\int_0^{tf(1)}K'(u)\lfloor  f^{-1} (u/t)\rfloor \d u
		=t\int_0^{f(1)}K'(ts)\lfloor  f^{-1} (s)\rfloor \d  s.
	\end{equation}
	Consequently, 
	\begin{equation}\label{eq:control}
		\left|\mathcal{S}(t)-t\int_0^{f(1)}K'(ts) f^{-1} (s) \d  s\right|
		\le \int_0^{tf(1)}|K'(u)| \d  u.
	\end{equation}
\end{proposition}

\begin{proof} 
	Since $\lfloor  f^{-1} (u/t)\rfloor\ge1$ for $0<u\le tf(1)$, assumption \eqref{eq:intergal} implies
	\[
	\int_0^{tf(1)}|K'(u)| \d  u<\infty.
	\]
	Thus, by the fundamental theorem of calculus and the assumption  $K(0)=0$, we have
	\begin{equation*}\label{eq:equ}
		K(tf(n))=\int_0^{tf(n)}K'(u) \d  u =\int_0^{tf(1)}K'(u)\1_{(0,tf(n)]}(u) \d  u, \qquad \forall n\geq1.
	\end{equation*}
	Then,  by the assumption \eqref{eq:intergal}, we obtain
	\begin{align*}
		\sum_{n=1}^{\infty}|K(tf(n))|
		%		&\le\sum_{n=1}^{\infty}\int_0^{tf(n)}|K'(u)| \d  u\\
		&\leq\sum_{n=1}^{\infty}\int_0^{tf(1)}|K'(u)| \1_{(0,tf(n)]}(u) \d  u\\
		&=\int_0^{tf(1)}|K'(u)|\sum_{n=1}^{\infty} \1_{(0,tf(n)]}(u) \d  u\\
		&=\int_0^{tf(1)}|K'(u)|\lfloor  f^{-1} (u/t)\rfloor \d  u<\infty,
	\end{align*}
	where Tonelli's theorem is used for the first equality and the following fact is used for the last equality:
	\begin{equation*}
		\sum_{n=1}^{\infty} \1_{(0,tf(n)]}(u)
		=\#\{n\ge1:tf(n)\ge u\}=\#\{n\ge1:n\le  f^{-1} (u/t)\}=\lfloor  f^{-1} (u/t)\rfloor.
	\end{equation*}
	We have thus proved the absolute convergence of the series defining $\mathcal{S}(t)$.
	Therefore, Fubini's theorem gives
	\begin{equation*}
		\mathcal{S}(t)
		=\sum_{n=1}^{\infty}\int_0^{tf(n)}K'(u) \d  u
		=\int_0^{tf(1)}K'(u)\sum_{n=1}^{\infty} \1_{(0,tf(n)]}(u) \d  u
		=\int_0^{tf(1)}K'(u)\lfloor  f^{-1} (u/t)\rfloor \d  u.
	\end{equation*}
	This is the first integral representation of $\mathcal{S}(t)$ in \eqref{eq:represtation}. The other representation follows from the change of variables $u=ts$.
	
	By the second formula in \eqref{eq:represtation}, we get
	\[
	\mathcal{S}(t)-t\int_0^{f(1)}K'(ts) f^{-1} (s) \d  s
	=t\int_0^{f(1)}K'(ts)\left(\lfloor  f^{-1} (s)\rfloor- f^{-1} (s)\right) \d  s.
	\]
	Since $0\le  f^{-1} (s)-\lfloor  f^{-1} (s)\rfloor<1$, we obtain
	\[
	\left|\mathcal{S}(t)-t\int_0^{f(1)}K'(ts) f^{-1} (s) \d  s\right|
	\le t\int_0^{f(1)}|K'(ts)| \d  s
	=\int_0^{tf(1)}|K'(u)| \d  u.
	\]
\end{proof}

The following equivalence is an immediate corollary. This will allow us to get a more or less explicit asymptotic expression for $\mathcal S(t)$ as $t\to \infty$,  when the inverse function $ f^{-1} $ and the derivative $K'$ have nice asymptotic behaviour near zero and at infinity, respectively.

\begin{corollary}\label{coro:error}
	Under the notation and all assumptions of Proposition~\ref{prop:representation}, with the absolute integrability condition \eqref{eq:intergal} strengthened to hold for every $t>0$, suppose further that
	\begin{equation}\label{eq:error-small}
		\int_0^{tf(1)}|K'(u)| \d  u
		=o\left(t\int_0^{f(1)}K'(ts) f^{-1} (s) \d  s\right)
		\qquad(t\to\infty).
	\end{equation}
	Then
	\begin{equation*}
		\mathcal S(t)\sim t\int_0^{f(1)}K'(ts) f^{-1} (s) \d  s.
	\end{equation*}
\end{corollary}
As the first application of Proposition~\ref{prop:representation}, let us re-examine
Sytaja's formula in Proposition~\ref{prop:sytaja}.  For $K(u)=\log(1+u)$ with $u\ge0$, the summation
function $\mathcal{S}$ defined in \eqref{eq:sum-funct}
and its derivative appear in Sytaja's formula.
More precisely,
\begin{equation*}
	\mathcal{S}(t)=\sum_{n=1}^{\infty}\log(1+tf(n)), \qand \mathcal{S}'(t)=\sum_{n=1}^{\infty}\frac{f(n)}{1+tf(n)}, \qquad \forall t>0,
\end{equation*}
where  $f:[1,\infty)\to(0,f(1)]$ is a continuous, strictly decreasing function such that
$
\sum_{n=1}^{\infty}f(n)<\infty.
$
Note that the function $t\mathcal{S}'(t)$ can also be viewed as a special case of \eqref{eq:sum-funct} by taking  $K(u)=\frac{u}{1+u}$ for $u\geq0$.  We now specify $f(x)=x^{-a}$, for $x\geq1$, with $a>1$.  Proposition~\ref{prop:representation} gives the following asymptotics
\begin{equation*}
	\mathcal{S}(t)=\frac{\pi}{\sin(\pi/a)}t^{1/a}+O(\log t),
	\qquad
	\mathcal{S}'(t)=\frac{\pi}{a\sin(\pi/a)}t^{1/a-1}+O(t^{-1}),
	\qquad \text{as }t\to\infty.
\end{equation*}
We omit the details of the proof. For these asymptotics, see \cite[p.~269]{lifshits1995} and~\cite[Example~4.1]{DLL1998}.

\subsection{Asymptotics of a family of functions}
Here we present another application of 	Proposition~\ref{prop:representation}.
Namely, we present a proof of  Proposition~\ref{prop:asymp}.

Recall that the  functions concerned  are
\[
\mathcal{S}_{a,p,m}(\lambda)
:=
\sum_{n=1}^{\infty}K(\lambda f(n))
=
\sum_{n=1}^{\infty}
\frac{(\lambda n^{- a })^p}
{(1+\lambda n^{- a })^m},
\qquad \forall \lambda>0,
\]
where $a>1$ and $p,m>0$. These sum functions 
correspond to the choices $f(x)=x^{-a}$, for $x\ge1$, 
and $K(u)=u^p/(1+u)^m$, for $u \ge 0$.

\begin{proof}[Proof of Proposition \ref{prop:asymp}]

	Observe that the inverse of $f(x)=x^{- a }$ for $x\geq1$ is
	$
	f^{-1}(s)=s^{-1/a }$ for $ 0<s\le1,
	$
	and the derivative of $K$ is
	\[
	K'(u) 
	=\frac{u^{p-1}[p+(p-m)u]}{(1+u)^{m+1}},
	\qquad \text{for } u>0.
	\]
	%	For use below, we extend $f^{-1}$ to $(0,\infty)$ by the same formula;
	%	its interpretation as $f^{-1}$ is restricted to $0<s\le1$.	
	Note that the function
	$
	| K'(u) |f^{-1}(u)\sim p\,u^{p-1-1/a }
	$ as $u\to0^+$.
	Since $p>\frac1{ a }$, 
	%	the function $|K'|f^{-1}$ is integrable
	%	on the interval $(0,1]$.
	%	In particular, 
	for every $\lambda>0$, we have
	\begin{equation}\label{eq:integral-K}
		\int_0^\lambda | K'(u) |
		\left\lfloor f^{-1}(u/\lambda)\right\rfloor \d  u
		\le
		\lambda^{1/a }
		\int_0^\lambda | K'(u) |u^{-1/a } \d  u
		<\infty.	
	\end{equation}
	%Note that the sum $\sum_{n=1}^{\infty} f(n) <\infty$ and  $f(1)=1$. 
	Hence,  Proposition \ref{prop:representation} applies and yields
	$
	\mathcal{S}_{a,p,m}(\lambda)
	=\int_0^\lambda  K'(u) 
	\left\lfloor
	\left(\frac{u}{\lambda}\right)^{-1/a }
	\right\rfloor \d  u
	$ 
	and 
	\begin{equation}	\label{eq:error}
		\left|
		\mathcal{S}_{a,p,m}(\lambda)
		-
		\int_0^\lambda  K'(u) \left(\frac{u}{\lambda}\right)^{-1/a } \d  u
		\right|
		\le\int_0^\lambda | K'(u) | \d  u\qquad \text{for } \lambda>0.
	\end{equation}
	%	which correspond to the special forms in \eqref{eq:represtation} and \eqref{eq:control}, respectively.
	%	Since $ K'(u) =O(u^{p-1})$ as $u\to0^+$ and
	%	$ K'(u) =O(u^{p-m-1})$ as $u\to\infty$, for $p\ne m$, we have
	Notice that
	\begin{equation}\label{eq:K-0-infty}
		K'(u) =O(u^{p-1}) \quad \text{as } u\to0^+, \qand 	K'(u) =O(u^{p-m-1}) \quad \text{as } u \to\infty.
	\end{equation}
	%$ K'(u) =O(u^{p-1})$ as $u\to0^+$ with $p>0$, 
	% $K'(u) $ is integrable on any finite interval $(0,a]$ for $0<a<\infty$. Moreover, 
	% \begin{equation}\label{eq:K-infty}
		% 	K'(u) =O(u^{p-m-1}) \quad \text{as } u \to\infty.
		% \end{equation}
	% $ K'(u) =O(u^{p-m-1})$ as $u\to\infty$. 
	Since $p>0$, $K'(u) $ is absolutely integrable on  $(0,1]$. Hence, for $p\ne m$, we have
	\begin{equation}\label{eq:variation}
		\int_0^\lambda | K'(u) | \d  u
		=O(1+\lambda^{p-m})
		\qquad(\lambda\to\infty).
	\end{equation}
	For $p=m$,  $ K'(u) =\frac{m u^{m-1}}{(1+u)^{m+1}}$ for $u>0$. Consequently,
	$
	%	 K'(u) =\frac{m u^{m-1}}{(1+u)^{m+1}},
	%	\qquad
	\int_0^\lambda | K'(u) | \d  u
	=\left(\frac{\lambda}{1+\lambda}\right)^m\le1$ for every $ \lambda>0.$	
	Thus, \eqref{eq:variation} also holds when $ p=m$.

	We now prove the first two cases of Proposition \ref{prop:asymp} by  estimating the integral  on the
	left-hand side of \eqref{eq:error} and then using
	\eqref{eq:variation} to control the error.
	We begin with the case
	$\frac{1}{ a }<p<m+\frac{1}{ a }$.
	In this range, consider the integral $C_{a,p,m}$ associated with \eqref{eq:error}
	\[
	C_{a,p,m}
	:=\int_0^\infty  K'(u) u^{-1/a } \d  u,
	\]
	which converges absolutely. Indeed,  \eqref{eq:K-0-infty} gives
	\[
	K'(u) u^{-1/a }
	=O\!\left(u^{p-1-1/a }\right) \,\,
	\text{as }u\to0^+, \qand 
	K'(u) u^{-1/a }
	=O\!\left(u^{p-m-1-1/a }\right) \,\,
	\text{as }u\to\infty.
	\]
	Hence, using integration by parts and Euler's beta integral, we obtain
	\begin{equation}\label{eq:I-end}
		\begin{aligned}
			C_{a,p,m}
			&=\left[K(u)u^{-1/a }\right]_0^\infty
			+\frac1{ a }
			\int_0^\infty K(u)u^{-1-1/a } \d  u
			=\frac1{ a }
			\int_0^\infty
			\frac{u^{p-1-1/a }}{(1+u)^m} \d  u\\
			&=\frac1{ a }
			B\!\left(p-\frac1{ a },
			m+\frac1{ a }-p\right)=\frac{
				\Gamma\!\left(p-\frac1{ a }\right)
				\Gamma\!\left(m+\frac1{ a }-p\right)
			}{ a \,\Gamma(m)}
			%\cancel{=:C_{a,p,m}} 
			<\infty.
		\end{aligned}
	\end{equation}
	Here, the second equality follows from
	$
	K(u)u^{-1/a }
	\sim u^{p-1/a }$ as $u\to0^+$	and	$K(u)u^{-1/a }
	\sim u^{p-m-1/a } $ as $u\to\infty.$
	Moreover, the second estimate in \eqref{eq:K-0-infty} gives a constant $K_{a,p,m}>0$ such that the tail of the integral  $C_{a,p,m}$ verifies
	\[
	\lambda^{1/a}\left|\int_\lambda^\infty
	K'(u) u^{-1/a } \d  u \right|
	\le K_{a,p,m} \lambda^{1/a}	
	\int_\lambda^\infty
	u^{p-m-1-1/a } \d  u
	=O(\lambda^{p-m}) \qquad (\lambda\to\infty).
	\]
	Substituting this estimate and
	$\lambda^{1/a}$ times \eqref{eq:I-end}
	into \eqref{eq:error}, and then combining with \eqref{eq:variation}, 
	we obtain the asymptotic estimate in
	Proposition~\ref{prop:asymp} for the case
	$\frac1a<p<m+\frac1a$.
	%	\[
	%	\mathcal{S}_{a,p,m}(\lambda)
	%	=C_{a,p,m}\lambda^{1/a }
	%	+O(1+\lambda^{p-m}).
	%	\]
	%	Since $p-m<\frac1{ a }$, the error term is
	%	$o(\lambda^{1/a })$.
	%	This proves \eqref{eq:subcritical}.
	
	For the case $p=m+\frac1{ a }$, 
	we have
	\[
	K'(u)u^{-1/a }
	=\frac{u^{m-1}[p+(p-m)u]}{(1+u)^{m+1}}
	=\frac1{ a  u}+O(u^{-2})
	\qquad(u\to\infty).
	\]
	Moreover, since $K'(u)u^{-1/a}\sim p\,u^{m-1}$
	as $u\to0^+$ and $m>0$, the integrand is
	integrable near zero.
	Consequently,
	\begin{equation*}
		\int_0^\lambda  K'(u) u^{-1/a } \d  u
		=\frac1{ a }\log\lambda+O(1) \qquad(\lambda\to\infty).
	\end{equation*}
	%	On the other hand, \eqref{eq:variation} gives
	%$
	%	\int_0^\lambda | K'(u) | \d  u
	%	=O\!\left(\lambda^{1/a }\right)$ as $\lambda\to\infty).$
	Combining this with  \eqref{eq:error} and \eqref{eq:variation} yields the estimate in Proposition \ref{prop:asymp} for $p=m+\frac1{ a }$.
	
	It remains to consider the case $p>m+\frac1{ a }$.
	In this range, we can directly argue using the defining series.
	Observe that
	\[
	\mathcal{S}_{a,p,m}(\lambda)
	=\sum_{n=1}^{\infty}
	\frac{\lambda^p n^{- a  p}}
	{(1+\lambda n^{- a })^m}
	=\lambda^{p-m}\sum_{n=1}^{\infty}
	\frac{n^{- a (p-m)}}{(1+n^{ a }/\lambda)^m}.
	\]
	Also observe that, for each fixed $n\ge1$, the general term
	of the last series tends to $n^{- a (p-m)}$ as
	$\lambda\to\infty$, and that it is bounded by
	$n^{- a (p-m)}$ for every $\lambda>0$.
	Since $ a (p-m)>1$, the series
	$\sum_{n=1}^\infty n^{- a (p-m)}$ is summable.
	The dominated convergence theorem therefore yields
	\[
	\lim_{\lambda\to\infty}\lambda^{m-p}\mathcal{S}_{a,p,m}(\lambda)
	=\sum_{n=1}^{\infty}n^{- a (p-m)}
	=\zeta\!\left( a (p-m)\right).
	\]
	This proves the last estimate in Proposition \ref{prop:asymp}.
\end{proof}

\appendixheading{Appendix B}
\label[appendix]{sec:entropy}

In this  appendix,  for completeness we shall give a brief proof of Theorem~\ref{thm:ellipsoid-entropy}, which estimates  metric entropy of infinite dimensional Hilbert ellipsoids.  	We begin with the  finite dimensional case.

\subsection{Covering numbers of Euclidean ellipsoids}\label{sec:covering-numbers-finite-dimen}

Let \(m\in\mathbb N\) and \(a_1,\ldots,a_m>0\). Recall the definition of a finite dimensional ellipsoid:
\[
E_m (a_1, \ldots, a_m)
:=
\left\{
x=(x_1,\ldots,x_m)\in\mathbb R^m:
\sum_{n=1}^m\frac{|x_n|^2}{a_n^2}\leq1
\right\}.
\]
We shall give two-sided estimates for the covering numbers
\(N_\rho(E_m(a_1,\ldots,a_m))\) in Lemma \ref{lem:volume} below.  These estimates will be used to estimate the metric entropy of Hilbert
ellipsoids in the next subsection, via
finite dimensional projections.

\begin{lemma}
	\label{lem:volume}
	Let \(m\in\mathbb N\) and let \(a_1,\ldots,a_m>0\).
	Then for every \(\rho>0\),
	\begin{equation}
		\label{eq:finite-dimensional-ellipsoid-cover}
		\prod_{n=1}^m\frac{a_n}{\rho}
		\leq
		N_\rho\left( E_m (a_1, \ldots, a_m)\right)
		\leq
		2^m\prod_{n=1}^m
		\left(1+\frac{2a_n}{\rho}\right).
	\end{equation}
\end{lemma}

\begin{proof}
	For convenience, throughout this proof we write the Euclidean ellipsoid
	\(E_m(a_1,\ldots,a_m)\) simply as \(E_m\). 	Let \(B_m\) be the Euclidean unit  closed  ball in \(\mathbb R^m\).  
	Observe that \(E_m\)
	is obtained from \(B_m\) by scaling the \(n\)-th coordinate by \(a_n\). Then,  by volume comparison, we have
	\begin{equation}\label{eq:vol-ineq}
		N_\rho(E_m ) \operatorname{vol}(\rho B_m) \geq 	\operatorname{vol}(E_m )=
		\operatorname{vol}(B_m)\prod_{n=1}^m a_n, 
	\end{equation}
	where  \(\rho B_m\) denotes the Euclidean ball of radius \(\rho\) centred at the origin in \(\mathbb R^m\). 
	Substituting
	\(\operatorname{vol}(\rho B_m)=\rho^m\operatorname{vol}(B_m)\)
	into \eqref{eq:vol-ineq}, we obtain the lower bound in
	\eqref{eq:finite-dimensional-ellipsoid-cover}.

	It remains to prove the upper bound. Let \(z_1,\ldots,z_M\) be a maximal
	\(\rho\)-separated subset of \(E_m\).  By maximality, the balls
	\(z_j+\rho B_m\), \(1\leq j\leq M\), cover \(E_m\). Hence, 
	\begin{equation*}\label{eq:M}
		N_\rho(E_m)\leq M.
	\end{equation*}
	Note that the balls
	\(z_j+\frac{\rho}{2}B_{m}\) have pairwise disjoint interiors. 
	
	We shall  bound the number $M$ using the following inclusion
	\begin{equation}\label{eq:upper-bound-M}
		\mathop{\cup}\limits_{j=1}^{M} \, z_j+\frac{\rho}{2}B_{m} \subset E_m ( 2 a_1 + \rho, \dots , 2 a_m + \rho  ) . 
	\end{equation}
	Observe that the balls
	\(z_j+\frac{\rho}{2}B_{  m}\) are contained in
	\(E_{  m}+\frac{\rho}{2}B_{  m}\). For any fixed
	\(
	y\in E_{  m}+\frac{\rho}{2}B_{  m},
	\)
	we can write \(y=x+v\) for some \(x\in E_{  m}\) and
	\(v\in\frac{\rho}{2}B_{  m}\). By the triangle inequality in
	the weighted Euclidean norm, we have
	\[
	\begin{aligned}
		\left(
		\sum_{n=1}^{ m}
		\frac{|y_n|^2}{(a_n+\rho/2)^2}
		\right)^{1/2}
		&\le
		\left(
		\sum_{n=1}^{ m}
		\frac{|x_n|^2}{(a_n+\rho/2)^2}
		\right)^{1/2}
		+
		\left(
		\sum_{n=1}^{ m}
		\frac{|v_n|^2}{(a_n+\rho/2)^2}
		\right)^{1/2}
		\\
		&\le
		\left(
		\sum_{n=1}^{ m}
		\frac{|x_n|^2}{a_n^2}
		\right)^{1/2}
		+
		\frac{2}{\rho}\|v\|_2
		\le 2.
	\end{aligned}
	\]
	
	Therefore, the latter discussion provides  the inclusion 
	\[E_{  m}+\frac{\rho}{2}B_{  m}  \subset E_m ( 2 a_1 + \rho, \dots , 2 a_m + \rho  )\]
	and hence proves \eqref{eq:upper-bound-M}.  
	
	Taking volumes on both sides of \eqref{eq:upper-bound-M}, we obtain
	\[   M \left(\frac{\rho}{2}\right)^m \vol (B_{  m})  
	%		\le \vol \left( E_{  m}+\frac{\rho}{2}B_{  m} \right)  
	\le  \vol ( E_m ( 2 a_1 + \rho, \dots , 2 a_m + \rho  )  )  =   2^{  m}\vol(B_{  m}) \prod_{n=1}^{  m} \left(a_n+\frac{\rho}{2}\right) .  \]
	%	\sout{ Using \(\operatorname{vol}(\rho B_m)=\rho^m\operatorname{vol}(B_m)\) once more, we obtain the  upper bound for \(M\), and hence the desired upper bound in \eqref{eq:finite-dimensional-ellipsoid-cover}.}
	This provides the upper bound in \eqref{eq:finite-dimensional-ellipsoid-cover} and concludes the proof. 
\end{proof}

\subsection{Metric entropy of  Hilbert ellipsoids}\label{sec:covering-numbers-infinite-dimen}

Having derived the metric entropy estimates for  finite dimensional ellipsoids, we now
turn to the infinite dimensional Hilbert ellipsoid.
Let \(s>0\) and \(R>0\). Recall that
the Hilbert ellipsoid is given by
\begin{equation*}
	E(s,R)
	:=
	\left\{u=(u_n)_{n\geq 1}\in \ell^2(\mathbb N):
	\sum_{n=1}^{\infty} n^{2s}|u_n|^2\leq R^2
	\right\}.
\end{equation*}

\begin{proof}[Proof of Theorem~\ref{thm:ellipsoid-entropy}]
	
	We write
	\(
	a_n:=R n^{-s},  
	\) $n\geq 1.$
	Then \(E(s,R)\) is the Hilbert ellipsoid with semi-axes \((a_n)_{n\geq 1}\), namely,
	\[
	E(s,R)
	=
	\left\{
	u=(u_n)_{n\geq 1}:
	\sum_{n=1}^{\infty}\frac{|u_n|^2}{a_n^2}\leq 1
	\right\}.
	\]
	We prove the lower and upper bounds in turn.
	
	Let 
	\(P_m\) be the projection from $\ell^2(\mathbb N)$ onto the first \(m\geq1\) coordinates.
	The image
	\[E_m(a_1, \ldots, a_m)=
	P_m E(s,R)=\left\{
	(u_1,\dots,u_m)\in \mathbb R^m:
	\sum_{n=1}^{m}\frac{|u_n|^2}{a_n^2}\leq 1
	\right\}\]
	is an ellipsoid in the Euclidean space $\R^m$. Observe that if \(E(s,R)\) is covered by \(N\) balls of radius \(\rho\) in
	\(\ell^2(\N)\), then \(E_m(a_1, \ldots, a_m)\) is covered by \(N\) Euclidean balls of radius
	\(\rho\) in \(\mathbb R^m\). Therefore, we get the following lower bound
	\begin{equation}\label{eq:relation}
		N_\rho\bigl(E(s,R)\bigr)
		\geq
		N_\rho\left( E_m(a_1, \ldots, a_m)\right).
	\end{equation}
	We are going to lower bound the covering number on the right-hand side of \eqref{eq:relation} for 
	\begin{equation*}\label{eq:m}
		m:=\left\lfloor \frac{t}{2}\right\rfloor \qquad \text{with} \qquad t:=\left( \frac{R}{\rho}\right)^{\frac1s}.
	\end{equation*}
	Since $0<\rho\leq R/4^s$, we have \(t\ge4\), and hence  
	\begin{equation}\label{eq:m-l-u}
		1 \leq \frac{t}4 \leq m \leq \frac{t}{2}.
	\end{equation} Taking logarithms in  \eqref{eq:relation} and the left-hand inequality in Lemma \ref{lem:volume}, and then using  the fact that \(
	a_n/\rho=(t/n)^s
	\), we obtain 
	\[
	\log N_\rho(E(s,R))
	\ge \log \prod_{n=1}^{m}\frac{a_n}{\rho} =
	s\sum_{n=1}^{m}\log\frac{t}{n}
	\ge
	sm\log\frac{t}{m}\geq \frac{s\log2}{4}\,t,
	\]
	where the last inequality follows from \eqref{eq:m-l-u}.
	This proves the lower bound with
	\(c_s=s(\log 2)/4\).

	We then provide the upper bound in the statement of this theorem.
	Recall that \(P_m\) denotes the projection onto the first \(m\)
	coordinates. Set \(Q_m:=I-P_m\). For the upper bound, we shall choose an 
	\(\hat{m}\) such that
	\(
	\|Q_{\hat{m}}u\|_{\ell^2(\mathbb N)}\le\rho/4
	\)
	for every \(u\in E(s,R)\). Then, \(u\) lies within
	\(\rho/4\) of its projection \(P_{\hat{m}}u\). So, every
	\(\rho/2\)-cover of \(E_{\hat{m}}(a_1, \ldots, a_{\hat{m}}):=P_{\hat{m}}E(s,R)\) induces a
	\(\rho\)-cover of \(E(s,R)\). Hence,
	\begin{equation} \label{eq:covering}
		N_\rho(E(s,R))
		\le
		N_{\rho/2}(E_{\hat{m}}(a_1, \ldots, a_{\hat{m}})).
	\end{equation}
	It remains to upper bound \(N_{\rho/2}(E_{\hat{m}}(a_1, \ldots, a_{\hat{m}}))\) by a
	finite dimensional volume comparison.

	Choose
	\begin{equation}\label{eq:hat-m}
		\hat{m}
		:=\left\lceil 4^{1/s}t\right\rceil =
		\Big\lceil
		\left( \frac{4R}{\rho}\right)^{1/s}
		\Big\rceil
		.
	\end{equation}
	Hence, for $u\in E(s,R)$,
	\[
	\|Q_{\hat{m}}u\|_{\ell^2(\mathbb N)}^2=\sum_{n>\hat{m}}|u_n|^2
	\leq
	\hat{m}^{-2s}\sum_{n>\hat{m}}n^{2s}|u_n|^2
	\leq
	\hat{m}^{-2s}R^2 \leq \left( \frac{\rho}{4}\right)^2.
	\]
	Applying the right-hand inequality in  Lemma \ref{lem:volume} at radius \(\rho/2\) and using
	\(a_n/\rho=(t/n)^s\),  we obtain
	\begin{equation}\label{eq:upper}
		\log N_{\rho/2}(E_{\hat{m}}(a_1, \ldots, a_{\hat{m}}))
		\le
		\hat{m}\log 2
		+
		\sum_{n=1}^{\hat{m}}
		\log\left(
		1+4\left(\frac{t}{n}\right)^s
		\right).
	\end{equation}
	By \eqref{eq:hat-m}, \(\hat m\le (4^{1/s}+1) t\),
	%		\(\hat m\le M_s t\),
	%		 (for example, $M_s=4^{1/s}+1$) 
	so the first term on the
	right-hand side of \eqref{eq:upper} is bounded by \(\left((4^{1/s}+1) \log 2 \right) t\). 
	%	Here, \(C_s>0\) denotes a constant depending only on \(s\). 
	To estimate the remaining sum of \eqref{eq:upper}, we split the sum into two parts: \(n\le t\) and
	\(t<n\le\hat m\). For \(n\le t\),
	\[
	\log\left(
	1+4\left(\frac{t}{n}\right)^s
	\right)
	\le
	\log 5+s\log\frac{t}{n}.
	\]
	Since \(x\mapsto\log(t/x)\) is decreasing on \([1,t]\), we have
	\[
	\sum_{n\le t}\log\frac{t}{n}
	\le
	\log t+\int_1^t\log\frac{t}{x}\,\mathrm dx
	=
	t-1.
	\]
	Thus the contribution from \(n\le t\) is bounded by  $(\log 5+s)t$.
	For \(t<n\le\hat m\), we have \((t/n)^s<1\), and hence
	\[
	\log\left(
	1+4\left(\frac{t}{n}\right)^s
	\right)
	\le
	\log 5.
	\]
	Since \(\hat m\le (4^{1/s}+1)t\), this contribution is  bounded by  \(\left((4^{1/s}+1) \log 5 \right) t\). Consequently,
	\[
	\log N_{\rho/2}(E_{\hat m}(a_1, \ldots, a_{\hat{m}}))
	\le
	 C_s   t,
	\]
	where $C_s=\left( \log 5+s +(\log2+\log 5)(4^{1/s}+1)\right) $.
	Together with \eqref{eq:covering} and the definition of \(t\), this
	proves the desired upper bound for
	\(\log N_\rho(E(s,R))\).
\end{proof}

\begin{remark}
	The assumption \(s>0\) is essential. If \(s=0\), then \(E(s, 1)\) defined in \eqref{eq:E(s,R)} is the unit
	ball of \(\ell^2(\N)\), which is not compact, and therefore cannot be covered by
	finitely many \(\rho\)-balls for \(0<\rho<1\). If \(s<0\), the set \(E(s, 1)\)
	is even unbounded in \(\ell^2(\N)\). Thus, the finite covering numbers for small
	\(\rho\) occur precisely in the compact case \(s>0\).
\end{remark}

%% \bibliographystyle{unsrt}   
%\bibliographystyle{myplain} 
%%	\bibliographystyle{alpha}
%%\small
%\bibliography{ref}
%%\nocite{*}

\printendnotes
%% \bibliographystyle{unsrt}   
%%\bibliographystyle{plain} 

%%\nocite{*}
%    

%  \printendnotes

\theendnotes
\end{document}